\documentclass[a4paper]{amsart}
\usepackage{graphicx}
\usepackage{amsaddr}
\usepackage{amsfonts}
\usepackage{amsmath}
\usepackage{appendix}
\usepackage{amsthm}
\usepackage{amssymb}
\usepackage{mathrsfs}
\usepackage{tikz}
\usepackage{pifont}
\usepackage[numbers]{natbib}
\usepackage[fit]{truncate}
\usepackage{color}
\usepackage{bm}
\usepackage{amsthm}
\usepackage{hyperref}
\hypersetup{hidelinks}
\usepackage{float}
\usepackage{geometry}
\allowdisplaybreaks[4]
\usetikzlibrary{positioning}
\usetikzlibrary{decorations,arrows}
\usetikzlibrary{decorations.markings}

\newcommand{\E}{\mathbb E}
\newcommand{\C}{\mathbb C}
\newcommand{\R}{\mathbb R}
\newcommand{\1}{\mathbf 1}
\newcommand{\dd}{\,d}
\newcommand{\mathrev}[1]{#1}

\theoremstyle{plain}
\newtheorem{theorem}{Theorem}[section]

\newtheorem{conjecture}[theorem]{Conjecture}

\newtheorem{corollary}[theorem]{Corollary}

\newtheorem{lemma}[theorem]{Lemma}

\newtheorem{proposition}[theorem]{Proposition}
\newtheorem{remark}[theorem]{Remark}

\title[Field Convergence and Multilinear Statistics of Zeta Zeros]{Field Convergence and Multilinear Statistics of the Zeros of the Riemann Zeta-Function}
\author{Yuchen Fan}
\address{Courant Institute, New York University, USA}
\email{yf2085@cims.nyu.edu}
\makeatletter
\@ifundefined{subjclassname@2020}{%
  \@namedef{subjclassname@2020}{%
    \textup{2020} Mathematics Subject Classification}%
}{}
\makeatother


\date{Nov 2026}

\begin{document}

\begin{abstract}
We study the asymptotic behavior of the random field
\[h\longmapsto
 \Im\log\zeta\left(\tfrac12+it+i\Delta_T h\right),
 \qquad t\sim\mathrm{Unif}[T,2T],
\]
as \(T\to\infty\), where \(0<\Delta_T\leq1\) and \(\Delta_T\log T\to\infty\). At the macroscopic scale \(\Delta_T=1\), this random field, after being properly weighted, converges in every negative Sobolev space to a random field with a log-correlated covariance kernel. In the mesoscopic regime \(\Delta_T\to0\), the weighted field separates into a random constant with diverging variance and a centered component that converges to a log-correlated Gaussian field.

We apply this field-level convergence to study the mesoscopic statistics of the non-trivial zeros of the Riemann zeta function. In particular, for a broad class of sufficiently regular test functions \(F\), we prove a Szeg\H{o}-type limit theorem for the multilinear statistics
\[
 \sum_{\gamma_1,\ldots,\gamma_k}
 F\left(L(\gamma_1-t),\ldots,L(\gamma_k-t)\right), \qquad L:=\Delta_T^{-1},
\]
where $\gamma_k$ ranges over the \textcolor{black}{ordinates} of the non-trivial zeros of $\zeta$. The leading fluctuations are Gaussian and agree with those of the corresponding multilinear statistics of the eigenvalues of the circular unitary ensemble of size \(N\asymp\log T\).

\end{abstract}

\maketitle
\tableofcontents
\section*{Statement on the relationship with the Riemann Hypothesis}
This work was done during the second semester of the author's PhD, between January and September 2026, before claimed proofs of the Riemann Hypothesis (RH) were announced. If the proofs of RH are valid, Conjecture \ref{conj:Re-log-zeta-field} holds, see Remark \ref{rm:equivalence-conj-1.3-1.4}.

\section{Introduction, Main Results and Conjectures}
Montgomery's work \cite{Montgomery1973PairCorrelation} on pair correlation revealed a close connection between the non-trivial zeros of the Riemann zeta function and random matrix theory. He showed that, under the Riemann Hypothesis, $$\lim_{N\to\infty }\frac{1}{N} \sum_{\substack{1 \leq j, k \leq N,\\j \neq k}} f\left(\frac{\gamma_j\log\gamma_j}{2\pi}-\frac{\gamma_k\log\gamma_k}{2\pi}\right) = \int_{\R}f(y)\left(1-\left(\frac{\sin \pi y}{\pi y}\right)^2\right) \mathrm{d} y,$$
where\textcolor{black}{,} (still under RH), \textcolor{black}{we write} $\frac{1}{2}+i\gamma_k$, $0\leq \gamma_1\leq \ldots$ for the non-trivial zeros, ordered by their height, and $f$ is a function with smooth Fourier transform with $\mathrm{supp}\hat{f}\subset(-1,1)$. Dyson then observed the limiting sine-kernel agrees with the pair correlation of the eigenvalues of the \emph{Circular Unitary Ensemble (CUE)}. Montgomery conjectured the support restriction on $\hat{f}$ could be removed.

One way to study this connection is through the linear statistic
\begin{equation}
    \label{eq:mesoscopic-stat}
    \sum_{\gamma} f\left(L(\gamma-t)\right)
\end{equation}
for some test function $f$, where $1\leq L\leq \log T$, $t$ is uniformly distributed on $[T,2T]$, and the sum runs over the ordinates $\gamma$ of the non-trivial zeros. Since the mean spacing between zeros near height $t$ is asymptotic to $2\pi/\log T$, the regime $L\asymp\log T$ is called \emph{microscopic}, which is studied by Hughes and Rudnick \cite{HughesRudnick2002LinearStatistics}.

In this paper, we focus on the regime $\mathrev{L\to\infty,\ }L=o(\log T)$, which is called \emph{mesoscopic}, and the regime $L=1$, which is called the \emph{macroscopic} scale. In contrast to the Dyson-Montgomery and Hughes-Rudnick analogy, the mesoscopic regime involves a larger window and yields Gaussian fluctuations. Under the Riemann hypothesis, Bourgade and Kuan \cite{BourgadeKuan2014StrongSzego} proved a strong Szeg\H{o}-type theorem and a finite-dimensional joint convergence for \eqref{eq:mesoscopic-stat}\textcolor{black}{, with} the same covariance as the corresponding mesoscopic statistic for CUE \cite{Soshnikov2002GaussianLimit}. Rodgers \cite{Rodgers2014ZeroCLT} simultaneously proved related mesoscopic central limit theorems, again under the Riemann hypothesis. Maples and Rodgers \cite{MaplesRodgers2015} removed this assumption in the regime of diverging variance.

In this paper, we will remove all the required hypotheses and obtain fully unconditional results by connecting the zero statistics with the study of the imaginary part of the logarithm of the Riemann Zeta function, without relying on any RH statement. For $u>0$, if $u$ is not equal to an ordinate of a zero, then \textcolor{black}{let} $N(u)$ \textcolor{black}{be} the number of non-trivial zeros with ordinates in $(0,u)$. If $u$ is equal to an ordinate of a zero, then $N(u)=\lim_{\varepsilon\to 0}(N(u+\varepsilon)/2+N(u-\varepsilon)/2)$. We extend $N$ to an odd function on $\R$ by reflection, with $N(0)=0$. For sufficiently smooth and decaying $f$, the Riemann--Stieltjes integral gives
\begin{equation}
    \label{eq:mesoscopic-stat-integral}
    \sum_{\gamma} f\left(L(\gamma-t)\right)=\int f(L(u-t))\dd N(u).
\end{equation}
The Riemann--von Mangoldt formula \cite[Section~9.3, p.~212]{TitchmarshZeta1986} states that, for $t\geq2$,
\begin{equation}
N(t)=\frac{t}{2\pi}\left(\log\frac{t}{2\pi}-1\right)+\frac78+S(t)+O(t^{-1}),\qquad S(t):=\frac1\pi\Im\log\zeta\left(\tfrac12+it\right)
\label{eq:positive-rvm-asymptotic}
\end{equation}
where the imaginary part of $\log\zeta$ on the critical line is defined by
\[
\Im\log\zeta\left(\tfrac12+it\right)
:=\lim_{\varepsilon\downarrow 0}\frac{1}{2}\Im\left(\int_{C_{t+\varepsilon}}\frac{\zeta'}{\zeta}\,\dd z+\int_{C_{t-\varepsilon}}\frac{\zeta'}{\zeta}\,\dd z\right),\quad 
\]
and $C_t$ is the piecewise linear contour joining $2$, $2+it$, and $\frac12+it$. We extend this quantity to an odd function on $\R$. Substituting \eqref{eq:positive-rvm-asymptotic} into \eqref{eq:mesoscopic-stat-integral} shows that the fluctuating term is
\[
\int f(L(u-t))\dd S(u)
=-\frac{1}{\pi}\int f^\prime(u)\Im\log\zeta(\tfrac{1}{2}+it+i\Delta_T u)\dd u,
\]
where $\Delta_T=L^{-1}$ and $(\log T)^{-1}\ll\Delta_T\leq1$. We have transferred the study of the limiting behaviour of the statistics \eqref{eq:mesoscopic-stat} to the study of the limiting behaviour of the random field
\[
h\longmapsto\Im\log\zeta(\tfrac{1}{2}+it+i\Delta_T h).
\]

On the other hand, Saksman and Webb \cite{saksman2020riemann} studied the field $h\mapsto\zeta(\frac12+it+i\Delta_Th)$ as a random generalized function and obtained functional limit theorems on the critical line. A central step in their argument is to approximate the logarithm of this field by a Gaussian model together with a smoother remainder. Consider the probability space $(\Omega,\mathcal{F},\mathbb{P})=([0,1], \mathcal{M}_{\mathrm{Bor}},\mathrm{Leb})$. Let $(\theta_k)_{k\geq1}$ be a sequence of independent random variables in this probability space, each uniformly distributed on $[0,1]$, and let $p_k$ be the $k$-th prime. For $N\geq1$, set
\begin{equation*}
\zeta_{N,\mathrm{rand}}(s)
:=
\prod_{k=1}^{N}
\left(
1-\frac{X_{p_k}}{p_k^s}
\right)^{-1},\qquad X_n:=\exp\left(2\pi i\sum^\infty_{k=1} v_{p_k}(n)\theta_k\right).
\end{equation*}
The variables $(X_n)_{n\geq1}$ are referred to as the \emph{Steinhaus random variables}. Saksman and Webb showed that, in a suitable negative Sobolev space, the weighted limit of $w(h)\zeta_{N,\mathrm{rand}}(\frac12+ih)$ as $N\to\infty$ agrees in distribution with the weighted limit of $w(h)\zeta(\frac12+it+ih)$ as $T\to\infty$, where $$w(h):=\frac{1}{1+h^2}$$ is a weight to ensure both fields are well defined in the negative Sobolev spaces. Their analysis suggests that the logarithmic field should be described by the weighted limit
\begin{equation*}
\lim_{N\to\infty}\mathrev{w(h)}\log\zeta_{N,\mathrm{rand}}
\left(\tfrac{1}{2}+ih\right)
=
\lim_{N\to\infty}\mathrev{w(h)}\sum_{k=1}^{N}\sum_{j\geq 1}
\frac{X_{p_k}^{j}}{j p_k^{j/2}}
e^{-ijh\log p_k}
\end{equation*}
in a negative Sobolev space; see the discussion following Conjecture 1.12 in \cite{saksman2020riemann}.

Our first result makes this approximation unconditional for the imaginary part of $\log\zeta$ and \textcolor{black}{establishes convergence} in the quadratic Wasserstein distance. For $t\in\R$, write $s_t:=\frac12+it$. For $s\in\mathbb R$, let $H^s(\R)$ be the completion of the Schwartz space under the norm
\[
  \|f\|_{H^s(\R)}^2
  :=\frac1{2\pi}\int_\R(1+|\xi|^2)^s
  |\widehat f(\xi)|^2\,\dd\xi,\qquad \hat{f}(\xi):=\int_\R f(x)e^{-ix\xi}\dd x
\]
To localize, we will also re-weight $\Im\log\zeta(s_{t+\Delta_Th})$ by $w(h)$, so that $w(h)\Im\log\zeta(s_{t+\Delta_Th})$ defines an element of $H^{-s}(\R)$ for any $s>0$. Throughout this work, all function spaces consist of real-valued functions, unless stated otherwise. When a complex-valued random field is considered, we use the canonical complexification of the corresponding real function space. For probability laws $P,Q$ on a complete separable metric space $(E,d_E)$ with finite second moments, define
\[
  \mathcal W_2(P,Q)_E
  :=\inf_{\substack{U\sim P\\V\sim Q}}
  \bigl(\E d_E(U,V)^2\bigr)^{1/2}.
\]
We also write $\mathcal W_2(U,V)_E$ for the distance between the laws of two random elements $U$ and $V$. For a Hilbert space $H$, we say a sequence of $H$-valued random variables $X_r:\Omega\to H$ converges in $L^2(\Omega;H)$ if there exists \textcolor{black}{an} $H$-valued random variable $X:\Omega\to H$ such that $\E \lVert X_r-X\rVert_H^2\to 0$.

\begin{theorem}
\label{thm:log-fixed} Define
\[
 \mathcal{L}_{\mathrm{ar}}(h):=\sum_p\sum_{j\geq1}
 \frac{X_p^j}{jp^{j/2}}e^{-ijh\log p},
 \qquad
 \mathcal{L}_{\mathrm{ar}}^{\Im}(h)
 :=\Im\mathcal{L}_{\mathrm{ar}}(h).
\]
For every $s>0$, the weighted series $w\mathcal L_{\rm ar}$ converges in $L^2(\Omega;H^{-s}(\R))$; i.e., $$\lim_{(P,J)\to\infty}\mathbb{E}\left\|\sum_{p\le P}\sum_{1\le j\le J}
 \frac{X_p^j}{jp^{j/2}}w(\cdot)e^{-ij(\cdot)\log p}- w(\cdot)\mathcal{L}_{\mathrm{ar}}(\cdot)\right\|^2_{H^{-s}(\R)}=0.$$ Moreover, as $T\to\infty$,
\[
\mathcal{W}_2\left(
 w\Im\log\zeta\left(s_{t+(\cdot)}\right),
 w\mathcal L_{\rm ar}^{\Im}
 \right)_{H^{-s}(\R)} \longrightarrow 0.
\]
\end{theorem}

We next consider the mesoscopic regime $\Delta_T\to0$ with $\Delta_T\log T\to\infty$, or equivalently $L\to\infty$ with $L=o(\log T)$. The argument of \cite[Section 5]{saksman2020riemann} suggests that the logarithmic field splits into a diverging random constant and a log-correlated field. To describe this decomposition, let $B^{\C}=2^{-1/2}(B^{(1)}+iB^{(2)})$ be a standard complex Brownian motion, where $B^{(1)}$ and $B^{(2)}$ are independent standard real Brownian motions, and define
\begin{align*}
  C_T:=\sum_{\Delta_T\log p\leq1}\sum_{j\geq 1}\frac{p^{-ijt}}{jp^{j/2}},\qquad  \mathcal G(h):=\int_0^\infty\frac{e^{-ihu}-\mathbf{1}_{u\leq 1}}{\sqrt u}\dd B_u^{\mathbb C}.
\end{align*}
The convergence of $\mathcal{G}(h)$ will be specified in Theorem \ref{thm:joint-convergence-meso} below. Write $C_T^{\Im}$ and $\mathcal G^{\Im}$ for their imaginary parts. It is also shown in \cite{saksman2020riemann} that, for every $s>0$ and $I=(0,1)$, the stochastic integral $\mathcal G$ converges in $L^2(\Omega;H^{-s}(I))$. Formally, the decomposition is
\begin{align*}
 \Im\log\zeta\left(s_{t+\Delta_T(\cdot)}\right)-C_T^{\Im}
 \approx&\Im\left[
 \sum_{\Delta_T\log p\leq 1}\sum_{j\geq 1}\frac{p^{-ijt}}{jp^{j/2}}\left(e^{-ijh\Delta_T\log p}-1\right)
 +\sum_{\Delta_T\log p>1}\sum_{j\geq 1}\frac{p^{-ijt}}{jp^{j/2}}e^{-ijh\Delta_T\log p}\right]\\
 \approx& \Im\int_0^1\frac{e^{-ihu}-1}{\sqrt u}\dd B_u^{\mathbb C}+\Im\int_1^\infty\frac{e^{-ihu}}{\sqrt u}\dd B_u^{\mathbb C}\approx\mathcal G^{\Im}(h).
\end{align*}
The constant $C_T^{\Im}$ has asymptotically Gaussian fluctuations with diverging variance and becomes asymptotically independent of $\mathcal G^{\Im}$. The next theorem makes this decomposition precise.
\begin{theorem}
    \label{thm:joint-convergence-meso}
    Let $s>0$, and suppose $\Delta_T\to0$ and $\Delta_T\log T\to\infty$. The limit \begin{equation}
        \label{eq:L2-limit-of-BM-int} w(h)\mathcal G^{\Im}(h)
 :=\lim_{A\to\infty}w(h)\Im
 \int_0^A\frac{e^{-ihu}-\mathbf 1_{\{u\leq1\}}}{\sqrt u}\dd B_u^{\mathbb C}
    \end{equation}
exists in $L^2(\Omega;H^{-s}(\R))$. With $C_T$ defined above, we have the joint convergence
\begin{equation}
     \label{eq:joint-convergence-meso}\left(
  \frac{C_T^{\Im}}{\sqrt{\frac12\log(1/\Delta_T)}},
  w\left(\Im\log\zeta\left(s_{t+\Delta_T(\cdot)}\right)-C_T^{\Im}
  \right)\right)
 \longrightarrow(Z_{\mathrm {real}},w\mathcal G^{\Im})
\end{equation}
in $\mathcal{W}_2$ distance on \(\mathbb R\times H^{-s}(\R)\), where $Z_{\mathrm {real}}$ is a standard real Gaussian random variable that is independent of $\mathcal G^{\Im}$. In particular,
\[
\mathcal W_2\left(
w\left(\Im\log\zeta\left(s_{t+\Delta_T(\cdot)}\right)
-C_T^{\Im}\right),
w\mathcal G^{\Im}
\right)_{H^{-s}(\R)}\longrightarrow0.
\]
\end{theorem}
To prove Theorems \ref{thm:log-fixed} and \ref{thm:joint-convergence-meso}, we first smooth $\Im\log\zeta(s_{t+\Delta_Th})$ in the variable $h$; see Section \ref{sec:smoothing-Im-log-zeta}. The key arithmetic innovation is to use Selberg's mean-square approximation for a suitably normalized primitive of the error in approximating $S(t)$ by a Dirichlet polynomial; see \cite[Theorem~5]{Selberg1946}. Proposition \ref{prop:log-raw-smoothed} shows that this smoothing is asymptotically negligible in a negative Sobolev space, while Proposition \ref{mollifyingzeta} replaces the smoothed field by a Dirichlet polynomial of length $T^{o(1)}$. The result for $\Delta_T=1$ then follows from a second-moment calculation, and the mesoscopic joint limit from higher-moment estimates; see Section \ref{sec:short-dirichlet-computation}.

Based on these two theorems, we conjecture the same holds for the real part of the logarithm of $\zeta$:
\begin{conjecture}
\label{conj:Re-log-zeta-field} Write $ \mathcal{L}_{\mathrm{ar}}^{\Re}(h)
 :=\Re\mathcal{L}_{\mathrm{ar}}(h),$ $C_T^{\Re}:=\Re C_T$ and $\mathcal G^{\Re}:=\Re\mathcal{G}$. For any $s>0$, we have
 \begin{equation}
    \label{eq:marco-conjecture}
    \mathcal{W}_2\left(
 w\log\left|\zeta\left(s_{t+(\cdot)}\right)\right|,
 w\mathcal L_{\rm ar}^{\Re}
 \right)_{H^{-s}(\R)} \longrightarrow 0.
\end{equation}
Moreover, if $\Delta_T\to0$ and $\Delta_T\log T\to\infty$, we have the joint convergence
\[\left(
  \frac{C_T^{\Re}}{\sqrt{\frac12\log(1/\Delta_T)}},
  w\left(\log\left|\zeta\left(s_{t+\Delta_T(\cdot)}\right)\right|-C_T^{\Re}
  \right)\right)
 \longrightarrow(Z,w\mathcal G^{\Re})\]
in $\mathcal{W}_2$ distance on \(\mathbb R\times H^{-s}(\R)\), where $Z$ is a standard real Gaussian random variable that is independent of $\mathcal G^{\Re}$. In particular,
\[
\mathcal W_2\left(
w\left(\log\left|\zeta\left(s_{t+\Delta_T(\cdot)}\right)\right|
-C_T^{\Re}\right),
w\mathcal G^{\Re}
\right)_{H^{-s}(\R)}\longrightarrow0.
\]
\end{conjecture}
\begin{remark}
 \label{rm:equivalence-conj-1.3-1.4}   Our proof for Theorem \ref{thm:joint-convergence-meso}, however, breaks down for $\log|\zeta|$ since there is no analogous result for Lemma \ref{lem:selberg-primitive-argument} without assuming the Riemann Hypothesis; the off-line zeros contribute to an error that cannot be controlled within current number-theoretic techniques. Following Littlewood's lemma \cite[Theorem~9.15]{TitchmarshZeta1986}, we have
\[
 \frac1T\int_T^{2T}
 \log\left|\zeta\left(\tfrac12+it\right)\right|\,\dd t
 =
 \frac{2\pi}{T}
 \sum_{\substack{T<\gamma\leq2T\\\sigma>\frac12}}
 \left(\sigma-\frac12\right)
 +O\left(\frac{\log T}{T}\right),
\]
where zeros are counted with multiplicity. Upon this observation, we will show in Appendix \ref{sec:equivalence} that, Conjecture \ref{conj:Re-log-zeta-field} is equivalent to the estimate \begin{equation}\label{eq:zero-density-estimate}
      \sum_{\substack{
                  T<\gamma\le 2T\\\sigma>\frac{1}{2}}}
       \left(\sigma-\frac12\right)=o(T).
\end{equation} A straightforward application of Selberg's zero density estimate \cite[Theorem~1]{Selberg1946} yields an $O(T)$ bound for the sum, but to improve to $o(T)$ we would require a much stronger density estimate for the zeros close to the critical line.
\end{remark}

We now return to the mesoscopic zero statistic \eqref{eq:mesoscopic-stat}. Theorem \ref{thm:joint-convergence-meso} yields a field-level limit for the mesoscopic zero process. Define the locally finite random signed measures
\begin{equation*}
  \Xi_{t,L}:=\sum_\gamma\delta_{L(\gamma-t)},
  \qquad
  \widetilde\Xi_{t,L}:=\Xi_{t,L}-\rho_T\,\dd x,\qquad \rho_T:=\frac{\Delta_T}{2\pi}\log\frac{T}{2\pi}.
\end{equation*}
Then \eqref{eq:mesoscopic-stat} is simply $\langle\Xi_{t,L},f\rangle$. For $\sigma>0$, let $\mathcal V_\sigma$ be the completion of $C_c^\infty(\R)$, the space of compactly supported smooth \textcolor{black}{functions} on $\R$, under the norm
\begin{equation*}
 \|f\|_{\mathcal V_\sigma}
 :=\|(1+x^2)f'(x)\|_{H^\sigma(\mathbb R)}.
\end{equation*}
Let $C_0(\R)$ denote the space of continuous functions on $\R$ vanishing at infinity. The following result is proved in Section \ref{subsec:one-dimensional-weighted-zero-limit}.
\begin{theorem}
\label{prop:one-dimensional-weighted-zero-limit} For every $\sigma>0$, every \(f\in\mathcal V_\sigma\) admits a unique $C_0(\R)$ representative, and we always identify \(f\) with this representative. Let \(\mathcal V_\sigma^*\) denote the dual space of \(\mathcal V_\sigma\), and define the bounded linear operator
\begin{equation}
 \mathfrak D:H^{-\sigma}(\mathbb R;\mathbb R)
 \longrightarrow\mathcal V_\sigma^*,\qquad  (\mathfrak DU)(f)
 :=-\frac1\pi
 \left\langle U,(1+x^2)f'\right\rangle.
 \label{eq:weighted-derivative-operator-action}
\end{equation}
Then, if $L\to\infty$ and $L=o(\log T)$, we have
\begin{equation}
 \widetilde\Xi_{t,L}\Longrightarrow\mathfrak D(w\mathcal G^{\Im})
 \quad\text{in }\mathcal V_\sigma^*.
 \label{eq:one-dimensional-weighted-zero-field-convergence}
\end{equation}
In particular, for every \(f\in\mathcal V_\sigma\),
\begin{equation}
     \langle\widetilde\Xi_{t,L},f\rangle
 \Longrightarrow\mathcal Z(f):=\mathfrak D(w\mathcal G^{\Im})(f)=-\frac1\pi
 \Im\left(i\int_0^\infty\sqrt u\widehat f(u)\dd B_u^{\mathbb C}\right).
  \label{eq:identification-of-the-field-with-integral}
\end{equation}
The stochastic integral on the right-hand side is well-defined in $L^2(\Omega)$, and
\begin{equation}
 \mathbb E[\mathcal Z(f)\mathcal Z(g)]
 =\frac1{4\pi^2}\int_{\mathbb R}|u|
 \widehat f(u)\overline{\widehat g(u)}\,\dd u,\qquad f,g\in\mathcal V_\sigma\text{ real-valued}
 \label{eq:weighted-zero-field-covariance}
\end{equation}
\end{theorem}

This result can also be extended to the multilinear case. In particular, we consider the statistic \begin{equation}
 S_k(L,t;F)
 := \left\langle
\Xi_{t,L}^{\otimes k},F
 \right\rangle=\sum_{\gamma_1,\ldots,\gamma_k}
 F\bigl(L(\gamma_1-t),\ldots,L(\gamma_k-t)\bigr)
 \label{eq:weighted-ordinary-multilinear-statistic}
\end{equation} for test functions $F$ belonging to a suitable subset of $C_0(\R^k)$ which is analogous to $\mathcal V_\sigma$. For $F:\mathbb R^k\to\R$ and $A=\{n_1,\ldots,n_{|A|}\}\subseteq[k]$, let $x_A$ denote the coordinates of $x$ indexed by $A$. That is, if $x=(x_1,\ldots,x_k)$, then $x_A=(x_{n_1},\ldots, x_{n_{|A|}})$. Define
\[
 F_A(x_A):=\int_{\mathbb R^{A^c}}F(x_A,x_{A^c})\,\dd x_{A^c},\qquad F_\varnothing=\int_{\R^k} F(x)\dd x
\]
with the convention $F_{[k]}=F$. For non-empty $A$, set $\partial_A:=\prod_{j\in A}\partial_{x_j}$ and $W_A(x_A):=\prod_{j\in A}w(x_j)^{-1}$. For $r\geq1$, let $H^\sigma_{\mathrm{mix}}(\R^r)$ be the completion of $C_c^\infty(\mathbb R^r)$ under the norm
\[
\|F\|_{H^\sigma_{\mathrm{mix}}(\R^r)}^2
  :={\frac1{(2\pi)^r}}\int_{\R^r}|\widehat F(\xi)|^2
  W^\sigma_{[r]}(\xi)\dd\xi<\infty.
\]
Let  $\mathfrak X_{k,\sigma}$ be the completion of $C_c^\infty(\mathbb R^k)$ under the norm
\begin{equation*}
 \|F\|_{\mathfrak X_{k,\sigma}}:=
 \sum_{\varnothing\neq A\subseteq[k]}
 \|W_A\partial_AF_A\|_{H^\sigma_{\mathrm{mix}}(\mathbb R^A)}.
\end{equation*}
The next theorem is proved in Section \ref{subsec:weighted-multidimensional-statistics}.

\begin{theorem}
\label{thm:multilinear-zeta-weighted}
Fix \(k\geq1\) and \(\sigma>0\). Every \(F\in\mathfrak X_{k,\sigma}\) \mathrev{admits a unique $C_0(\R^k)$ representative, and} every marginal \(F_A\) if $A\neq\varnothing$ admits a unique $C_0(\R^{|A|})$ representative. We always use these representatives when evaluating the corresponding multilinear statistics. Suppose that \(L\to\infty\) and \(L=o(\log T)\). For every \(F\in\mathfrak X_{k,\sigma}\), the multilinear statistic \eqref{eq:weighted-ordinary-multilinear-statistic} is absolutely convergent, and jointly over all nonempty $A\subseteq[k]$,
\begin{equation}
 \left\langle
 \widetilde\Xi_{t,L}^{\otimes|A|},F_A
 \right\rangle= \left\langle
 (\Xi_{t,L}-\rho_T\,\dd x)^{\otimes |A|},F_A
 \right\rangle
 \Longrightarrow
 \left\langle\mathcal Z^{\otimes|A|},F_A\right\rangle.
 \label{eq:weighted-all-centered-tensor-limits}
\end{equation}
Consequently, one has
\begin{equation}
\frac{S_k(L,t;F)-\rho_T^kF_\varnothing}{\rho_T^{k-1}}
 \Longrightarrow\mathcal Z(H_F),\qquad  H_F(x):=\sum_{j=1}^kF_{\{j\}}(x).
 \label{eq:weighted-leading-multilinear-limit}
\end{equation}
If $F$ is real-valued, the limit in \eqref{eq:weighted-leading-multilinear-limit} is a centered real Gaussian random variable with variance
\begin{equation}
 \operatorname{Var}(\mathcal Z(H_F))
 =\frac1{4\pi^2}\int_{\mathbb R}|u||\widehat H_F(u)|^2\,\dd u.
 \label{eq:weighted-leading-multilinear-variance}
\end{equation}
\end{theorem}

The proof of Theorem \ref{prop:one-dimensional-weighted-zero-limit} uses the Riemann--von Mangoldt formula \eqref{eq:positive-rvm-asymptotic} to transfer the convergence of the imaginary logarithmic field to convergence of $\widetilde\Xi_{t,L}$ in $\mathcal V_\sigma^*$. Theorem \ref{thm:multilinear-zeta-weighted} then follows from the continuity of Hilbert-space tensor powers, which yields the joint limits of $\langle\widetilde\Xi_{t,L}^{\otimes|A|},F_A\rangle$ for all nonempty $A\subseteq[k]$. 

\subsection{Connections to the CUE Eigenvalues} 
Related statistics of CUE eigenvalues were studied by Aguirre, Soshnikov, and Sumpter \cite{AguirreSoshnikovSumpter2021PairDependent} and by Aguirre and Soshnikov \cite{AguirreSoshnikov2022MesoscopicPair}, who considered
mesoscopic statistics depending on eigenangle differences. These observables are distinct from the multilinear statistics considered here. However, there is a parallel statement for mesoscopic CUE statistics in our setting, \textcolor{black}{which} follows directly from the joint mesoscopic central limit theorem for the CUE linear statistics
\cite{Soshnikov2000Local}. We will give a brief description here.

 Let $U_N$ be Haar-distributed on $\mathbf U(N)$, with eigenvalues $e^{i\theta_1},\ldots,e^{i\theta_N}$ and $\theta_1,\ldots,\theta_N\in(-\pi,\pi]$. Suppose that $L=L(N)\to\infty$ and $L=o(N)$, and define the periodic lift
\[
 \Xi_{N,L}^{\mathrm{CUE}}
 :=\sum_{j=1}^N\sum_{q\in\mathbb Z}
 \delta_{L(\theta_j+2\pi q)},
 \qquad
 \rho_{N,L}:=\frac{N}{2\pi L},
 \qquad
 \widetilde\Xi_{N,L}^{\mathrm{CUE}}
 :=\Xi_{N,L}^{\mathrm{CUE}}-\rho_{N,L}\,\dd x.
\]
Soshnikov's mesoscopic CUE central limit theorem \cite[Theorem~1]{Soshnikov2000Local}, together with the Cram\'er--Wold theorem, gives
\[
 \bigl(\langle\widetilde\Xi_{N,L}^{\mathrm{CUE}},f_j\rangle\bigr)_{j=1}^m
 \Longrightarrow
 \bigl(\mathcal Z(f_j)\bigr)_{j=1}^m
 \qquad
 f_1,\ldots,f_m\in C_c^\infty(\mathbb R).
\]
Consequently, for a finite sum of tensor products
\[
 F(x_1,\ldots,x_k)
 =\sum_{r=1}^R\prod_{j=1}^k f_{rj}(x_j),
 \qquad f_{rj}\in C_c^\infty(\mathbb R),
\]
we have, jointly over all nonempty $A\subseteq[k]$,
\[
 \left\langle
 \left(\widetilde\Xi_{N,L}^{\mathrm{CUE}}\right)^{\otimes|A|},F_A
 \right\rangle
 \Longrightarrow
 \left\langle\mathcal Z^{\otimes|A|},F_A\right\rangle.
\]
Expanding the centered measures gives the CUE analogue of \eqref{eq:weighted-leading-multilinear-limit}. This is the standard reduction of a multilinear statistic to its first-order projection; see also \cite{LytovaPastur2008Multilinear}. Thus the zeta-zero and CUE models are related by the mesoscopic dictionary
\begin{equation*}
 N\longleftrightarrow\log T,
 \qquad
 L^{-1}\longleftrightarrow\Delta_T,
 \qquad
 \frac{N}{2\pi L}
 \longleftrightarrow
 \frac{\log T}{2\pi L}.
\end{equation*}

The rest of the paper is structured in the following way: In Section 2, we prove that the raw imaginary logarithm field could be approximated by a field represented by \textcolor{black}{a} Dirichlet polynomial of length $T^{o(1)}$. In Section 3, we show the convergence of the Dirichlet polynomial to the desired limit and prove Theorem \ref{thm:log-fixed} and Theorem \ref{thm:joint-convergence-meso}. In Section 4, we will use our \textcolor{black}{results} in Theorem \ref{thm:log-fixed} and Theorem \ref{thm:joint-convergence-meso} to study the linear statistics, and prove Theorem \ref{prop:one-dimensional-weighted-zero-limit} and Theorem \ref{thm:multilinear-zeta-weighted}.\\

\noindent\textbf{Acknowledgments and AI declaration.}
The author would like to thank Paul Bourgade for his helpful discussion and insightful comments on the draft; the author would also like to thank Benjamin P. Eisley for the insightful comments on the draft. 

The author has used ChatGPT 5.6 sol for language editing and for generating the proofs of Lemma 3.7, Proposition 3.5 and \textcolor{black}{Appendices} A, B, C, with \textcolor{black}{the author's} manual revision afterwards; ChatGPT 5.6 sol has also pointed out Conjecture \ref{conj:Re-log-zeta-field} implies \eqref{eq:zero-density-estimate}, after the author has pointed out \eqref{eq:zero-density-estimate} is the key arithmetic estimate in Conjecture \ref{conj:Re-log-zeta-field}, and the author accepted this implication.

ChatGPT 5.6 sol has also pointed out the smoothing argument in Section \ref{sec:smoothing-Im-log-zeta} could be completely removed and every argument works with the unsmoothed field. However, the smoothing argument is fully developed by the author; he likes this argument, and the smoothing by a band limited function is necessary for using \textcolor{black}{Selberg's} convolution formula in Appendix \ref{sec:equivalence}.

\section{Approximating the Imaginary Logarithmic Field}
\label{sec:smoothing-Im-log-zeta}
In this section, we will approximate the imaginary logarithmic field in two steps. For the rest of the paper, we let $ \mu_T(dt):=\frac{1}{T}\mathbf{1}_{[T,2T]}\dd t$ be the law of $t$, and for any $ G\in L^1(\R)$ we let $G^\eta(x):=\frac{1}{\eta}G\left(\frac{x}{\eta}\right)$. Throughout the rest, we choose $\mathrev{\varepsilon_T:=(\Delta_T\log T)^{-1}}$. \mathrev{For $\Delta_T\to0$, set $\eta_T:=\varepsilon_T^{1/2}\Delta_T$; at $\Delta_T=1$, set $\eta_T:=(\log\log T)^{-a}$, where $a>\max\{1,1/(2s)\}$ for the given $s>0$.} We will convolve $\Im\log \zeta(s_{t+\Delta_Th})$ in the \mathrev{height variable} with a test function ${\mathrev{G}}^{\mathrev{\eta_T}}$, where ${\mathrev{G}}$, constructed in Lemma \ref{testfunctionGk}, \mathrev{is non-negative and has unit mass}. We will then show that the convolved field approximates the raw field well; see Proposition \ref{prop:log-raw-smoothed}. Then, we will show that the convolved field can be approximated by a field represented by a short Dirichlet polynomial in Proposition \ref{mollifyingzeta}. This completes the approximation.

\begin{lemma}[\mathrev{Test function}]
     \label{testfunctionGk} \mathrev{There exists} a non-zero smooth function $\mathrev{G}$ with the following properties:
    \begin{enumerate}
        \item   $G$ has mass 1 and $\operatorname{supp} (\widehat{\mathrev{G}})\subseteq [-1,1]$.
        \item Uniformly in $x \in \R$, we have $
 G(x)\ll e^{-|x|/(2\pi\log^2(|x|+10))}\textcolor{black}{.}
$
\item $G$ is \mathrev{even and non-negative} on $\R$.
    \end{enumerate}
\end{lemma}

\begin{proof}
By Lemma~5 of \cite{arguin2020fyodorovhiarykeatingconjecturei} (see also \cite{Ingham1934FourierTransforms}), there is a non-zero smooth function \(F_0\geq0\) such that $\operatorname{supp}\widehat F_0\subseteq[-2\pi ,2\pi ]$ and $ F_0(x)\ll e^{-|x|/\log^2(|x|+10)}$. We may take $$\mathrev{G(x)=\frac{F_0\left(\frac{x}{2\pi}\right)+F_0\left(-\frac{x}{2\pi}\right)}{4\pi \int_{\R} F_0(u)\,\dd u}.}$$
\end{proof}
Next, we will approximate the raw field by the convolved field.

\begin{proposition}
\label{prop:log-raw-smoothed}
For any \(s>0\)\mathrev{, if} \(\Delta_T\to0\) and \(\Delta_T\log T\to\infty\), then
\begin{align}
 \E_{\mu_T}\left\|w\left[
 \Im\log\zeta
 \left(s_{t+\Delta_T\left(\cdot\right)}\right)-\left(\Im\log\zeta
 *{\mathrev{G}}^{\mathrev{\eta_T}}\right)
 \left(s_{t+\Delta_T(\cdot)}\right)
 \right]\right\|_{H^{-s}(\R)}^2\ll
 \frac{\log(\Delta_T\log T)}{(\Delta_T\log T)^{\mathrev{\min\{s,1\}}}}
 =o(1).
\label{eq:log-raw-smoothed-weighted}
\end{align}
At \(\Delta_T=1\), if \(a>\max(1,1/(2s))\), the same argument with \({\mathrev{G}}^{\mathrev{\eta_T}}\) gives
\[
 \lim_{T\to\infty} \E_{\mu_T}\left\|w\left[
  \Im\log\zeta\left(s_{t+(\cdot)}\right)
  -\left(\Im\log\zeta
  *{\mathrev{G}}^{\mathrev{\eta_T}}\right)
  \left(s_{t+(\cdot)}\right)
  \right]\right\|_{H^{-s}(\R)}^2=0.
\]
\end{proposition}
We need two lemmas to prove this proposition; they follow from standard moment estimates for the imaginary part of the logarithm of $\zeta$.
\begin{lemma}
\label{lem:log-increment}
Uniformly for \(0<\Delta_T\leq1\) and \(|\Delta_Th|\leq T/2\),
\[
  \E_{\mu_T}\left|
  \Im\log\zeta(s_{t+\Delta_Th})
  -\Im\log\zeta(s_t)
  \right|^2
  \ll\log(2+|h|\Delta_T\log T).
\]
\end{lemma}

\begin{proof}
Take \(x=T/4\). We use Selberg's \(L^{2}\) approximation theorem for $\Im\log\zeta$ \cite{Selberg1946}: 
\[
  \frac1T\int_T^{2T}\left|
  \Im\log\zeta(s_t)
  -\Im\sum_{p\leq x}\frac{p^{-it}}{\sqrt p}
  \right|^2\dd t\ll1.
\]
The same estimate holds for $\Im\log\zeta(s_{t+\Delta_Th})$, since for \(|\Delta_Th|\leq T/2\), we have \[
  \frac1T\int_T^{2T}\left|
  \Im\log\zeta(s_{t+\Delta_Th})
  -\Im\sum_{p\leq x}\frac{p^{-i(t+\Delta_Th)}}{\sqrt p}
  \right|^2\dd t\ll   \frac1T\int_{\frac{T}{2}}^{\frac{5T}{2}}\left|
  \Im\log\zeta(s_t)
  -\Im\sum_{p\leq x}\frac{p^{-it}}{\sqrt p}
  \right|^2\dd t \ll1.
\]
For this lemma, the Montgomery--Vaughan estimate in Lemma \ref{lem:hilbert-montgomery-vaughan}, Mertens' theorem, and the trivial bound \(|e^{-ix}-1|\leq\min(2,|x|)\) together yield 
\begin{align*}
      \E_{\mu_T}\left|
  \Im\log\zeta(s_{t+\Delta_Th})
  -\Im\log\zeta(s_t)
  \right|^2\ll& 1+\frac1T\int_T^{2T}\left|
\Im\sum_{p\leq x}\frac{p^{-i(t+\Delta_Th)}}{\sqrt p}
  -\Im\sum_{p\leq x}\frac{p^{-it}}{\sqrt p}
  \right|^2\dd t\\
  \ll& 1+\sum_{p\leq T/4}
  \frac{|e^{-ih\Delta_T\log p}-1|^2}{p}
  \ll\log(2+|h|\Delta_T\log T).
\end{align*}
\end{proof}

\begin{lemma}
\label{lem:log-anchored-energy}
Let $F_T(h):=\Im\log\zeta
  \left(s_{t+\Delta_Th}\right).$ Uniformly for \(0<\Delta_T\leq1\) and \(\Delta_T\log T\geq10\), we have
\[
  \E_{\mu_T}\left\|
  w\left(F_T-F_T(0)\right)\right\|_{L^2(\R)}^2
  \ll \log(\Delta_T\log T).
\]
\end{lemma}

\begin{proof}
We use Fubini's theorem to compute the $h$-integral first. Split the $h$-integral into the regions $|h|\leq T/(2\Delta_T)$ and $|h|>T/(2\Delta_T)$. The part where $|h|>T/(2\Delta_T)$ is negligible. Indeed, the classical estimate $ S(u)\ll\log(2+|u|)$, which follows from \cite[Theorem~9.4, p.~214]{TitchmarshZeta1986}, gives $$ \int_{|h|>\frac{T}{2\Delta_T}}w(h)^2
 \E_{\mu_T}|F_T(h)-F_T(0)|^2\,\dd h\ll \int_{|h|>\frac{T}{2\Delta_T}} w(h)^2\log^2 (T+|h|\Delta_T)dh\ll T^{-1+o(1)}.$$
On \(|h|\leq T/(2\Delta_T)\), Lemma~\ref{lem:log-increment} and Fubini's theorem give
\begin{align*}
 \int_{|h|\leq \frac{T}{2\Delta_T}}w(h)^2
 \E_{\mu_T}|F_T(h)-F_T(0)|^2\,\dd h\ll
 \int_\R\frac{\log(2+|h|\Delta_T\log T)}
 {(1+h^2)^2}\,\dd h
 \ll\log(\Delta_T\log T).
\end{align*}
\end{proof}

\begin{proof}[Proof of Proposition \ref{prop:log-raw-smoothed}]
Let $A_T:=F_T-F_T(0)$. Since the kernel ${\mathrev{G}}^{\varepsilon_T^{\mathrev{1/2}}}$ has unit mass, we may replace $F_T$ by $A_T$. Put $ \mathcal S_\varepsilon (f)(h)
 :=({\mathrev{G}}^\varepsilon*f)(h)$ and write
\begin{equation}\label{equationwconvoluteAT}
 w\left(I-\mathcal S_{\varepsilon_T^{\mathrev{1/2}}}\right)A_T
 =\left(I-\mathcal S_{\varepsilon_T^{\mathrev{1/2}}}\right)(wA_T)+\int_\R {\mathrev{G}}^{\varepsilon_T^{\mathrev{1/2}}}(y)
 \left(w(h\mathrev{-}y)-w(h)\right)A_T(h\mathrev{-}y)\dd y.
\end{equation}
The inequality $ |w(h\mathrev{-}y)-w(h)|
 \ll (|y|+y^2)w(h\mathrev{-}y)$ and Minkowski's inequality show that the \(L^2(\R)\)-norm of the second term on the right-hand side of \eqref{equationwconvoluteAT} \textcolor{black}{is} $\ll{\varepsilon_T^{\mathrev{1/2}}}\|wA_T\|_{L^2(\R)}$. For the first term on the right-hand side of \eqref{equationwconvoluteAT}, Lemma~\ref{lem:negative-sobolev-multiplier} gives
\[
 \left\|\left(I-\mathcal S_{\varepsilon_T^{\mathrev{1/2}}}\right)(wA_T)\right\|_{H^{-s}(\R)}
 \ll{\varepsilon_T^{\mathrev{\min\{s,1\}/2}}}\|wA_T\|_{L^2(\R)}.
\]
Squaring, taking expectation, and applying Lemma~\ref{lem:log-anchored-energy} proves \eqref{eq:log-raw-smoothed-weighted}. For the case $\Delta_T=1$, use $\mathcal S_{\eta_T}$ in the same argument. Lemmas~\ref{lem:log-anchored-energy} and~\ref{lem:negative-sobolev-multiplier} give, for our choice of $a$, 
\[
 \E_{\mu_T}
 \|w(I-\mathcal S_{\eta_T})F_T\|_{H^{-s}(\R)}^2
 \ll_s
 \eta_T^{2\min\{s,1\}}\log\log T
 =
 (\log\log T)^{1-2a\min\{s,1\}}
 =o(1).
\]
\end{proof}

We next approximate the convolved field by a field represented by a short Dirichlet polynomial.
\begin{proposition}
\label{mollifyingzeta}
Let $s>0$, and suppose $\eta_T\mathrev{\to} 0$, while $\min\{\eta_T,\Delta_T\}\log T\to\infty$. Define the finite Dirichlet polynomial
\begin{equation}
 \mathcal L_{T,\Delta_T,\eta_T}(t,h)
 :=\sum_p\sum_{j\geq1}
 \frac{p^{-ij(t+\Delta_T h)}}{jp^{j/2}}
 \widehat {\mathrev{G}}(\mathrev{-}\eta_Tj\log p).
 \label{eq:imaginary-smoothed-prime-polynomial}
\end{equation}
Then
\begin{equation}
 \E_{\mu_T}
 \left\|w\left[
 (\Im\log\zeta*{\mathrev{G}}^{\eta_T})
 \left(s_{t+\Delta_T(\cdot)}\right)
 -\Im \mathcal L_{T,\Delta_T,\eta_T}(t,\cdot)
 \right]\right\|_{H^{-s}(\R)}^2
 \mathrev{\ll_s}\frac1{\eta_T\log T}=o(1).
 \label{eq:unconditional-imaginary-mollification}
\end{equation}
\end{proposition}

\begin{remark}
\label{shortdirichletremark}
Since $\operatorname{supp}\widehat {\mathrev{G}}\subseteq[-1,1]$, the polynomial in \eqref{eq:imaginary-smoothed-prime-polynomial} only contains prime powers satisfying $ j\log p\leq\eta_T^{-1}$. In particular, since $\eta_T^{-1}=o(\log T)$, its length is $T^{o(1)}$.
\end{remark}
The proof of Proposition \ref{mollifyingzeta} relies largely on Selberg's mean-square estimate for a primitive of the error in the prime approximation to the imaginary part of the logarithm of $\zeta$ \cite[Theorem~5]{Selberg1946}.
\begin{lemma}
\label{lem:selberg-primitive-argument} Put
\[
 A_\xi(v):=\frac1\pi\Im
 \sum_{2\le n\leq\xi}\frac{\Lambda(n)}{n^{1/2+iv}\log n}.
\]
If $2\leq\xi\leq T$, then there is a real constant $c_\xi$ such that
\begin{equation}
 H_\xi(u):=\int_0^u\bigl(S(v)-A_\xi(v)\bigr)\,\dd v+c_\xi
 \qquad\text{satisfies}\qquad
 \int_0^{3T}|H_\xi(u)|^2\,\dd u
 \ll\frac{T}{\log^2\xi}.
 \label{eq:selberg-primitive-argument-estimate}
\end{equation}
\end{lemma}

\begin{proof}
For $x\geq2$, set
\[
 c_x:=-\frac1\pi\sum_{2\le n\leq x}
 \frac{\Lambda(n)}{\sqrt n(\log n)^2}
 +\frac1\pi\int_{1/2}^{\infty}\log|\zeta(\sigma)|\,\dd\sigma.
\]
This is precisely the constant in Selberg's formula. Put $Y=3T$ and $\eta=(3T)^{\frac{1}{4}}$. The ``in particular'' part of Selberg's Theorem~5 \cite{Selberg1946}, taken with $a=3/4$ and moment parameter $k=1$, gives
\[
 \int_0^{3T}|H_\eta(u)|^2\,\dd u
 \ll\frac{T}{(\log T)^2}.
\]
It remains only to change the cutoff from $\eta$ to $\xi$.  Direct integration gives, if $\xi\leq\eta$,
\[
 H_\xi(u)-H_\eta(u)
 =\frac1\pi\sum_{\xi<n\leq\eta}
 \frac{\Lambda(n)\cos(u\log n)}{\sqrt n(\log n)^2};
\]
if $\eta<\xi$, the right-hand side is replaced by its negative with the endpoints interchanged. The Montgomery--Vaughan estimate in Lemma \ref{lem:hilbert-montgomery-vaughan}, applied with $\lambda_n=\log n$, therefore yields
\[
 \int_0^Y|H_\xi(u)-H_\eta(u)|^2\,\dd u
 \ll \left(Y+\max\{\xi,\eta\}\right)
 \sum_{\min\{\xi,\eta\}<n\leq\max\{\xi,\eta\}}
 \frac{\Lambda(n)^2}{n(\log n)^4}\ll \frac{T}{(\log\min\{\xi,\eta\})^2}.
\]
The triangle inequality and $\log\xi\leq\log T$ now prove \eqref{eq:selberg-primitive-argument-estimate}.
\end{proof}
\begin{proof}[Proof of Proposition \ref{mollifyingzeta}]
This follows from an application of Lemma \ref{lem:selberg-primitive-argument}. Choose $ \log\xi:=\sqrt{{(\log T)/\eta_T}}$. Then $\log\xi=o(\log T)$ and $\eta_T\log\xi=\sqrt{\eta_T\log T}\to\infty$. Remark \ref{shortdirichletremark} therefore gives the exact equality
\begin{equation*}
 \pi(A_\xi*{\mathrev{G}}^{\eta_T})(t+\Delta_T h)
 =\Im \mathcal L_{T,\Delta_T,\eta_T}(t,h).
\end{equation*}
Since \(H_\xi'=S-A_\xi\), integration by parts gives
\begin{equation*}
 \left((S-A_\xi)*{\mathrev{G}}^{\eta_T}\right)(u)
 =
 \mathrev{\int_{\R}}H_\xi(u\mathrev{-}y)({\mathrev{G}}^{\eta_T})'(y)\,\dd y
\end{equation*}
where the constant $c_\xi$ does not contribute because $({\mathrev{G}}^{\eta_T})'$ has integral zero. The boundary term vanishes because of the polynomial growth of $H_\xi$. Indeed, the classical estimate $ S(u)\ll\log(2+|u|)$, which follows from \cite[Theorem~9.4, p.~214]{TitchmarshZeta1986}, and the bound $|A_\xi(u)|
 \ll\sqrt\xi$, which follows from Mertens' theorem, give, uniformly for $u\in \R$,
\begin{equation}
     H_\xi(u)
 \ll
 (1+|u|)\bigl(\log(2+|u|)+\sqrt\xi\bigr).
 \label{eq:Hxi-polynomial-growth}
\end{equation}
This polynomial growth, together with the almost exponential decay in Lemma~\ref{testfunctionGk}, also justifies all applications of Fubini's theorem below. Put
\[
 \mathcal E_{T}(t,h)
 :=
 \left((S-A_\xi)*{\mathrev{G}}^{\eta_T}\right)(t+\Delta_Th).
\]
We divide the \(h\)-integral into $\mathcal C_T:=\{h:|\Delta_Th|\leq T/2\}$ and its complement. If \(h\in\mathcal C_T\), \(T\leq t\leq2T\), and \(|y|\leq T/4\), then $t+\Delta_Th\mathrev{-}y$ lies in $[0,3T]$. Minkowski's inequality and \eqref{eq:selberg-primitive-argument-estimate} therefore give
\begin{align*}
 &
 \left(\E_{\mu_T}
 \left|
 \int_{|y|\leq T/4}
 H_\xi(t+\Delta_Th\mathrev{-}y)({\mathrev{G}}^{\eta_T})'(y)\,\dd y
 \right|^2\right)^{\frac{1}{2}}
 \leq 
 \int_{|y|\leq T/4}|({\mathrev{G}}^{\eta_T})'(y)|
\sqrt{\E_{\mu_T}
 |H_\xi(t+\Delta_Th\mathrev{-}y)|^2}
\dd y\\
 \leq & \int_{|y|\leq T/4}|({\mathrev{G}}^{\eta_T})'(y)|
 \left(
 \frac1T\int_0^{3T}
 |H_\xi(t)|^2\,\dd t
 \right)^{1/2}\dd y
 \ll
 \frac{\|({\mathrev{G}}^{\eta_T})'\|_{L^1}}{\log\xi}
 =
 \frac{\|{\mathrev{G}}'\|_{L^1}}{\eta_T\log\xi}.
\end{align*}
The part where \(|y|>T/4\) is negligible. Indeed, $\widehat{{\mathrev{G}}}\in C^\infty_c(\R)$ implies \({\mathrev{G}}'\) is a Schwartz function, which further implies that for every \(B>0\), uniformly for $0\mathrev{<} \eta_T\leq 1$,
\[
 \int_{|y|>T/4}
 (1+|y|)^B |({\mathrev{G}}^{\eta_T})'(y)|\,\dd y
 \mathrev{\ll_B}T^{-B}.
\]
Together with \eqref{eq:Hxi-polynomial-growth}, this shows that the part where \(|y|>T/4\) contributes \(\mathrev{O_B}(T^{-B})\), uniformly for \(h\in\mathcal C_T\). We have consequently proved
\begin{equation*}
 \frac1T\int_T^{2T}|\mathcal E_{T}(t,h)|^2\,\dd t
 \mathrev{\ll}
 \frac1{\eta_T^2\log^2\xi}
 =
 \frac1{\eta_T\log T}
\end{equation*}
uniformly for $h\in\mathcal C_T$. Since \(w\in L^2(\R)\), Fubini's theorem gives
\begin{equation}
 \frac1T\int_T^{2T}\int_{\mathcal C_T}
 w(h)^2|\mathcal E_{T}(t,h)|^2\,\dd h\,\dd t
 \mathrev{\ll}\frac1{\eta_T\log T}.
 \label{eq:imaginary-mollification-central-range}
\end{equation}
It remains to estimate \(\mathcal C_T^{\,c}\). The preceding bounds on \(S\) and \(A_\xi\), together with the rapid decay of \({\mathrev{G}}^{\eta_T}\), give, uniformly for \(T\leq t\leq2T\),
\begin{equation}
 |\mathcal E_{T}(t,h)|
 \mathrev{\ll}
 \log(2+T+\Delta_T|h|)+\sqrt\xi.
 \label{eq:imaginary-mollification-tail-pointwise}
\end{equation}
Set $ H_0:={T}/{(2\Delta_T)}$, define recursively $ H_j:=2^jH_0$ for $j\geq 1$, and let $ D_j:=\{h:H_j<|h|\leq2H_j\}$. Since \(w(h)^2\ll H_j^{-4}\) on \(D_j\), it follows from \eqref{eq:imaginary-mollification-tail-pointwise} that
\begin{equation}
 \frac1T\int_T^{2T}\int_{D_j}
 w(h)^2|\mathcal E_{T}(t,h)|^2\,\dd h\dd t\mathrev{\ll}
 \frac{\xi+\log^2(2+T+\Delta_TH_j)}{H_j^3}.
\end{equation}
Summing over \(j\geq0\), and using \(\Delta_T\leq1\) and \(\xi=T^{o(1)}\), we obtain
\begin{equation}
 \frac1T\int_T^{2T}\int_{\mathcal C_T^{\,c}}
 w(h)^2|\mathcal E_{T}(t,h)|^2\,\dd h\,\dd t\mathrev{\ll}
 \frac{\Delta_T^3}{T^3}
 \sum_{j\geq0}2^{-3j}
 \left(\xi+(\log T+j)^2\right)
 \mathrev{\ll} T^{-3+o(1)}.
 \label{eq:imaginary-mollification-tail-range}
\end{equation}
Combining \eqref{eq:imaginary-mollification-central-range} and \eqref{eq:imaginary-mollification-tail-range}, we have
\[
 \E_{\mu_T}
 \left\|
 w\left((S-A_\xi)*{\mathrev{G}}^{\eta_T}\right)
 (t+\Delta_T(\cdot))
 \right\|_{L^2(\R)}^2
 \mathrev{\ll}\frac1{\eta_T\log T}.
\]
Finally, since \(L^2(\R)\) embeds continuously into \(H^{-s}(\R)\), the preceding estimate proves \eqref{eq:unconditional-imaginary-mollification}.
\end{proof}

\section{The Imaginary Logarithmic Field Limit: Proof of Theorem~\ref{thm:log-fixed} and Theorem \ref{thm:joint-convergence-meso}}
\label{sec:short-dirichlet-computation}
\mathrev{Take $\eta_T$ as in Section~\ref{sec:smoothing-Im-log-zeta}.} Proposition \ref{mollifyingzeta} and Proposition \ref{prop:log-raw-smoothed} give
\begin{equation}
    \label{eq:Im-log-after-smoothing} w(\cdot)\Im\log\zeta
 \left(s_{t+\Delta_T(\cdot)}\right)
 = w(\cdot)\Im\mathcal L_{T,\Delta_T,\eta_T}(t,\cdot)
 +o_{L^2(H^{-s}(\R))}(1).
\end{equation}
We will then use $\Im\mathcal L_{T,\Delta_T,\eta_T}$ to prove Theorem~\ref{thm:log-fixed} and Theorem \ref{thm:joint-convergence-meso}. This is because the moments of $\mathcal L_{T,\Delta_T,\eta_T}$ are computable, as it is a short Dirichlet polynomial; see Remark \ref{shortdirichletremark}.
\subsection{The Macroscopic Imaginary Logarithmic Field: Proof of Theorem~\ref{thm:log-fixed}}
\label{subsec:marcoscopic-limit}
By Steinhaus orthogonality and Lemma~\ref{lem:log-modes}, for every $s>0$,
\begin{equation}
\label{eq:Lar-convergence} \sum_p\sum_{j\geq1}
 \frac{\|we^{-ij(\cdot)\log p}\|_{H^{-s}(\R)}^2}{j^2p^j}
 \ll_s
 \sum_p\frac1{p(1+\log p)^{2s}}
 +\sum_p\sum_{j\geq2}\frac1{j^2p^j}
 <\infty,
\end{equation}
where the first series converges by Mertens' theorem. Thus the finite prime-power truncations of $w\mathcal L_{\rm ar}$ are Cauchy in $L^2(\Omega;H^{-s}(\R))$, which shows the Steinhaus series in Theorem \ref{thm:log-fixed} converges in the desired sense. The following proposition confirms that $w\mathcal L_{T,1,\eta_T}$ converges to $w\mathcal L_{\rm ar}$ in the $\mathcal W_2$-distance in ${H^{-s}(\R)}$.

\begin{proposition}
\label{thm:log-smoothed-fixed}
Fix \(s>0\). Choose \(\mathrev{a>\max(1,1/(2s))}\) and put $\eta_T=(\log\log T)^{-a}$. If $t$ is distributed according to $\mu_T$, we have
\[
\lim_{T\to\infty}\mathcal{W}_2\left( w\mathcal L_{T,1,\eta_T}, w\mathcal L_{\rm ar}\right)_{H^{-s}(\R)}=0.
\]
\end{proposition}

\begin{proof}
We approximate $\mathcal L_{T,1,\eta_T}$ by \[
 \mathcal L^\prime_{M,N,T}(t,h)
 :=
 \sum_{\substack{p,j\geq 1 \\ p\leq N\text{ and }j\leq M}}
 \frac{p^{-ijt}}{jp^{j/2}}e^{-ijh\log p}
  \widehat {\mathrev{G}}\left(\mathrev{-}{\eta_Tj\log p}\right).
\]
Remark \ref{shortdirichletremark}, Corollary \ref{lem:hilbert-mv-short-dirichlet-higher}, and Lemma~\ref{lem:log-modes} give, for each fixed \(N\) and \(M\),
\begin{align*}
  \E_{\mu_T}\left\|w
  \left(\mathcal L_{T,1,\eta_T}-\mathcal L^\prime_{M,N,T}\right)\right\|^2_{H^{-s}(\R)}
\ll_{s,{\mathrev{G}}}\sum_{\substack{p,j\geq1\\p>N\text{ or }j>M}}
  \frac1{j^2p^j(1+\log p^j)^{2s}}.
\end{align*}
For any $\varepsilon>0$, we may choose $N(\varepsilon)$ and $M(\varepsilon)$ large enough so that the rightmost sum is $<\varepsilon$. As $T\to\infty$, $(p^{-ijt})_{p\leq N,j\leq M}$ converges to $(X^j_p)_{p\leq N,j\leq M}$ in distribution, and hence $\mathcal{L}^{\prime}_{M,N,T}(t,h)$ converges to $$\mathcal{L}_{M,N,\rm ar}(h):= \sum_{\substack{p,j\geq 1 \\ p\leq N\text{ and }j\leq M}}
 \frac{X_p^j}{jp^{j/2}}e^{-ijh\log p}.$$ The second moment of the $H^{-s}(\R)$ norm of $w\mathcal L^\prime_{M,N,T}$ also converges to that of $w\mathcal{L}_{M,N,\mathrm{ar}}$ by Corollary \ref{lem:hilbert-mv-short-dirichlet-higher}. Finally, by a direct computation, we have
\[
 \E\left\|w\left(\mathcal{L}_{M,N,\mathrm{ar}}-\mathcal{L}_{\rm ar}\right)\right\|^2_{H^{-s}(\R)}
=\sum_{\substack{p,j\geq1\\p>N\ {\rm or}\ j>M}}
 \frac{\left\|we^{-ij(\cdot)\log p}\right\|_{H^{-s}(\R)}^2}{j^2p^{j}}
  \ll_s\varepsilon.
\]
This proves Proposition \ref{thm:log-smoothed-fixed}.
\end{proof}

\begin{proof}[Proof of Theorem \ref{thm:log-fixed}] The convergence of $w\mathcal{L}_{\mathrm{ar}}$ follows from \eqref{eq:Lar-convergence}. Proposition~\ref{thm:log-smoothed-fixed}, followed by the continuous real-linear map $F\mapsto\Im F$, gives convergence of $w\Im\mathcal L_{T,1,\eta_T}$ to $w\mathcal L_{\rm ar}^{\Im}$. The theorem follows from \eqref{eq:Im-log-after-smoothing} and the triangle inequality in $\mathcal W_2$.
\end{proof}

\subsection{The Mesoscopic Imaginary Logarithmic Field: Proof of Theorem \ref{thm:joint-convergence-meso}}
\label{subsec:mesoscopic-limit} 
Following \eqref{eq:Im-log-after-smoothing}, we separate the smoothed field into the first-prime-power field and the higher-prime-power field:
\begin{align*}
  \mathcal P_T(h)
  :=\sum_p\frac{p^{-it}}{\sqrt p}
  &\widehat {\mathrev{G}}\left(\mathrev{-}\mathrev{\eta_T}\log p
\right)
  \left(e^{-ih\Delta_T\log p}
  -\1_{\{\Delta_T\log p\leq1\}}\right),
\\
  \mathcal R_T(h)
  :=\sum_p\sum_{j\geq2}
  &\frac{p^{-ijt}e^{-ijh\Delta_T\log p}}{jp^{j/2}}
  \widehat {\mathrev{G}}\left(
  \mathrev{-}\mathrev{\eta_T}j\log p\right).
\end{align*} By \eqref{eq:imaginary-smoothed-prime-polynomial}\mathrev{,} we have \begin{equation}
 \mathcal L_{T,\Delta_T,\mathrev{\eta_T}}(t,h)
 =\mathcal{P}_T(h)+\mathcal{R}_T(h)+\sum_{\Delta_T\log p\leq1}
  \frac{p^{-it}}{\sqrt p}
  \widehat {\mathrev{G}}\left(
 \mathrev{-}{\mathrev{\eta_T}\log p}\right)
 \label{eq:imaginary-smoothed-prime-polynomial-new}
\end{equation}
First, we will show that the field $\mathcal{R}_T$ converges to a random constant function.
\begin{proposition}
\label{prop:mesoscopic-higher-prime-powers} The series
\begin{equation*}
 \mathcal R_\infty
 :=
 \sum_p\sum_{j\geq2}\frac{X_p^j}{jp^{j/2}}
\end{equation*}
converges in $L^2$, and for any $s\geq 0$,
\begin{align*}
 \mathcal W_2\left(
 w\mathcal R_T,
w\mathcal R_\infty
 \right)_{H^{-s}(\R)}
 &\longrightarrow 0.
\end{align*}
\end{proposition}

\begin{proof}[Proof of Proposition~\ref{prop:mesoscopic-higher-prime-powers}]
First, a simple second-moment computation shows that the prospective limiting series $\mathcal R_\infty$ is Cauchy and hence converges in \(L^2\), with $\E\left|\mathcal{R}_\infty\right|^2=\sum_{\substack{p}}\sum_{j\geq 2}\frac1{j^2p^j}.$ Set
\[
 D_T(h):=\mathcal R_T(h)-\mathcal R_T(0)= \sum_p\sum_{j\geq2}
 \frac{p^{-ijt}}{jp^{j/2}}
 \widehat {\mathrev{G}}\left(\mathrev{-}\mathrev{\eta_T}j\log p\right)
 \left(e^{-ih\Delta_Tj\log p}-1\right).
\]
For each non-negative integer $r$, Remark \ref{shortdirichletremark}, Corollary \ref{lem:hilbert-mv-short-dirichlet-higher} (with \(k=1\)), and Lemma~\ref{lem:higher-oscillatory-mode-estimates} give
\begin{align*}
 \E_{\mu_T}\|wD_T\|_{H^r(\R)}^2
 &\ll_{r,{\mathrev{G}}}
 \Delta_T^2
 \sum_p\sum_{j\geq2}
 \frac{(\log p)^2}{p^j}+\sum_{\ell=1}^{r}\Delta_T^{2\ell}
 \sum_p\sum_{j\geq2}
 \frac{j^{2\ell-2}(\log p)^{2\ell}}{p^j}\longrightarrow 0.
\end{align*}
By the same argument as in the proof of Proposition \ref{thm:log-smoothed-fixed}, we have, as $T\to\infty$, $ \mathcal W_2\left(
\mathcal R_T(0),
 \mathcal R_\infty
 \right)_{\mathbb C} \to0.$ Finally, the triangle inequality gives
\begin{align*}
 \mathcal W_2\left(w\mathcal R_T,
w\mathcal R_\infty
 \right)_{H^{-s}(\R)}\leq
 \left(\E_{\mu_T}\|wD_T\|_{H^{-s}(\R)}^2\right)^{1/2}+\|w\|_{H^{-s}(\R)}
 \mathcal W_2\left(\mathcal R_T(0),\mathcal R_\infty\right)_{\mathbb C}
 \longrightarrow0.
\end{align*}
\end{proof}

Consider the random constant
\begin{align*}
  C_{T,{\mathrev{G}}}:=\sum_{\Delta_T\log p\leq1}
  \frac{p^{-it}}{\sqrt p}
  \widehat {\mathrev{G}}\left(
 \mathrev{-}{\mathrev{\eta_T}\log p}\right)+\sum_p\sum_{j\geq2}\frac{p^{-ijt}}{jp^{j/2}}
  \widehat {\mathrev{G}}\left(\mathrev{-}\mathrev{\eta_T}j\log p\right).
\end{align*}
\textcolor{black}{Equations} \eqref{eq:Im-log-after-smoothing} and \eqref{eq:imaginary-smoothed-prime-polynomial-new} \textcolor{black}{give}
\begin{equation}
 w(h) \Im\log\zeta
 \left(s_{t+\Delta_Th}\right)
 = w(h) \Im\left(\mathcal P_T(h)+\mathcal R_T(h)-\mathcal R_T(0)+C_{T,{\mathrev{G}}}\right)
 +o_{L^2(H^{-s}(\R))}(1).
 \label{eq:mesoscopic-imaginary-smoothed-decomposition}
\end{equation}
We will next show that $C_{T,{\mathrev{G}}}$ is a good approximation to $C_T$ under $\mu_T$, and thus we may work with this new constant.
\begin{lemma}
\label{lem:CT-Gk-equivalence}
As $T\to\infty$, we have
\begin{equation*}
 \E_{\mu_T}\left|C_{T,{\mathrev{G}}}-C_T\right|^2
 \longrightarrow0.
\end{equation*}
\end{lemma}

\begin{proof}
Set \(J_T:=\lfloor\varepsilon_T^{\mathrev{-1/4}}\rfloor\). By definition,
\begin{align*}
 C_{T,{\mathrev{G}}}-C_T=
 \sum_{\Delta_T\log p\leq1}\frac{p^{-it}}{\sqrt p}
 \left[\widehat {\mathrev{G}}\left(\mathrev{-}\mathrev{\eta_T}\log p\right)-1\right]
+
 \sum_p\sum_{j\geq2}
 \frac{p^{-ijt}}{jp^{j/2}}
 \left[\widehat {\mathrev{G}}\left(\mathrev{-}j\mathrev{\eta_T}\log p\right)
 -\mathbf 1_{\{\Delta_T\log p\leq1\}}\right].
\end{align*}
Since \(\widehat {\mathrev{G}}\) is bounded, the terms with \(j>J_T\) satisfy
\[
 \sup_t
 \left|
 \sum_p\sum_{j>J_T}
 \frac{p^{-ijt}}{jp^{j/2}}
 \left[\widehat {\mathrev{G}}\left(\mathrev{-}j\mathrev{\eta_T}\log p\right)
 -\mathbf 1_{\{\Delta_T\log p\leq1\}}\right]
 \right|
 \ll_{{\mathrev{G}}}
 \sum_{j>J_T}\frac1j\sum_p\frac1{p^{j/2}}
 \longrightarrow0.
\]
Every prime power in the sums with \(j\leq J_T\) is \(T^{o(1)}\). Corollary~\ref{lem:hilbert-mv-short-dirichlet-higher} therefore gives
\begin{align*}
 \E_{\mu_T}|C_{T,{\mathrev{G}}}-C_T|^2
=&
 \underbrace{\sum_{\Delta_T\log p\leq1}\frac{\left|\widehat {\mathrev{G}}\left(\mathrev{-}\mathrev{\eta_T}\log p\right)-1\right|^2}{p}}_{=:A_T}\\
+&
 \underbrace{
 \sum_p\sum_{j=2}^{J_T}
 \frac{\left|\widehat {\mathrev{G}}\left(\mathrev{-}j\mathrev{\eta_T}\log p\right)
 -\mathbf 1_{\{\Delta_T\log p\leq1\}}\right|^2}{j^2p^j}}_{=:B_T}
 +o(1).
\end{align*}
\mathrev{The unit mass of $G$ and finite first moment give} \(\widehat {\mathrev{G}}(\xi)-1=O_{{\mathrev{G}}}(\mathrev{|\xi|})\) as \(\xi\to0\). Hence
\[
 A_T\ll_{{\mathrev{G}}}
 \mathrev{\varepsilon_T}
 \sum_{\Delta_T\log p\leq1}
 \frac{(\Delta_T\log p)^{\mathrev{2}}}p
 \ll_{{\mathrev{G}}}\mathrev{\varepsilon_T}\longrightarrow0.
\]
For each fixed \(p\) and \(j\geq2\), $ \mathbf 1_{\{\Delta_T\log p\leq1\}}\to1$ and $\widehat {\mathrev{G}}\left(\mathrev{-}j\mathrev{\eta_T}\log p\right)
 \to\widehat {\mathrev{G}}(0)=1.$ The dominated convergence theorem, together with \(\sum_p\sum_{j\geq2}j^{-2}p^{-j}<\infty\), yields
\[
 0\leq B_T\leq
 \sum_p\sum_{j\geq2}
 \frac1{j^2p^j}
 \left|\widehat {\mathrev{G}}\left(\mathrev{-}j\mathrev{\eta_T}\log p\right)
 -\mathbf 1_{\{\Delta_T\log p\leq1\}}\right|^2
 \longrightarrow0.
\]
Thus \(\E_{\mu_T}|C_{T,{\mathrev{G}}}-C_T|^2\to0\).
\end{proof}
We will also compute the variance of $C_T$ to show that it matches the correct standard deviation normalization.
\begin{proposition}
\label{prop:scale-of-CT} Suppose \(\Delta_T\to0\) and \(\Delta_T\log T\to\infty\). Under $\mu_T$, we have
\[
\E_{\mu_T}|C_T|^2=\log(1/\Delta_T)+O(1).
\]
\end{proposition}
\begin{proof}
Put $ P_T:=e^{1/\Delta_T}$ and $Y_T:=\max\{P_T^2,\log T\}$, and consider the following truncated version of $C_T$:
\[
 A_T(t):=
 \sum_{\substack{p\leq P_T,\ j\geq1\\p^j\leq Y_T}}
 \frac{p^{-ijt}}{jp^{j/2}}.
\]
Since $\Delta_T\log T\to\infty$, we have $Y_T=T^{o(1)}$. Moreover, all terms with $j=1,2$ are included in $A_T$. Consequently,
\begin{align*}
 \sup_t|C_T-A_T(t)|\leq
 \mathrev{\sum_p}\sum_{\substack{\mathrev{j\geq3}\\p^j>Y_T}}
 \frac1{jp^{j/2}}\leq
 Y_T^{-1/12}
 \sum_p\sum_{j\geq3}\frac1{jp^{5j/12}}
 \ll Y_T^{-1/12}.
\end{align*}
Corollary~\ref{lem:hilbert-mv-short-dirichlet-higher} and Mertens' theorem give
\begin{align*}
 \E_{\mu_T}|A_T|^2=
 \left(1+O\left(\frac{Y_T}{T}\right)\right)
 \sum_{\substack{p\leq P_T,j\geq1\\p^j\leq Y_T}}
 \frac1{j^2p^j}=
 \sum_{p\leq P_T}\frac1p+O(1)
 =\log(1/\Delta_T)+O(1).
\end{align*}
Finally, Cauchy--Schwarz yields
\begin{align*}
 \left|
 \E_{\mu_T}|C_T|^2-\E_{\mu_T}|A_T|^2
 \right|
 &\leq
 2\|A_T\|_{L^2(\mu_T)}
   \|C_T-A_T\|_{L^2(\mu_T)}
 +\|C_T-A_T\|_{L^2(\mu_T)}^2\\
 &\ll
 Y_T^{-1/12}\sqrt{1+\log(1/\Delta_T)}+Y_T^{-1/6}
 =o(1),
\end{align*}
which concludes the proposition.
\end{proof}
Next, put $ \ell_T:=\log(1/\Delta_T)$; we will show that
\begin{equation}
 \left(
 \frac{C_{T,{\mathrev{G}}}}{\sqrt{\ell_T}},
 w\mathcal{P}_T
 \right)
 \longrightarrow
 (Z,w\mathcal G)
 \qquad
 \text{in $\mathcal{W}_2$ distance on }
 \mathbb C\times H^{-s}(\R),
 \label{eq:joint-under-mu}
\end{equation}
where \(Z\) is a standard circular complex Gaussian, independent of \(\mathcal G\). To show this, we will use the following proposition
\begin{proposition}
\label{prop:hilbert-gaussian-short-dirichlet}
Let \(H\) be a separable complex Hilbert space. For each \(T\), let \(\mathcal N_T\) be a non-empty finite set of primes such that $\max\mathcal{N}_T=T^{o(1)}$. Let \(a_{p,T}\in H\), and define
\[
 D_T(t):=\sum_{p\in\mathcal N_T}a_{p,T}p^{-it},
 \qquad \text{where }t\sim\mu_T.
\]
Assume the following:
\begin{enumerate}
\item \[
 \lim_{T\to\infty}\max_{p\in\mathcal N_T}\|a_{p,T}\|_H=0,\qquad \lim_{T\to\infty} \sum_{p\in\mathcal N_T}\|a_{p,T}\|_H^2=
 \E\|\mathrev{\mathcal Y}\|_H^2;
\]
\item There exists a centered proper complex Gaussian random element \(\mathrev{\mathcal Y}\in L^2(\Omega;H)\) such that, for every \(\Lambda,\Gamma\in H^*\),
\[
 \lim_{T\to\infty}\sum_{p\in\mathcal N_T}
 \Lambda(a_{p,T})
 \overline{\Gamma(a_{p,T})}=
 \E\left[
 \Lambda(\mathrev{\mathcal Y})\overline{\Gamma(\mathrev{\mathcal Y})}
 \right].
\]

\end{enumerate}
Then, as $T\to\infty$,
\[
 \mathcal W_2\left(
D_T,
\mathrev{\mathcal Y}
 \right)_H
 \longrightarrow0.
\]
\end{proposition}

The proof uses the following standard characterization of \(\mathcal W_2\) convergence, which follows directly from \cite[Definition~6.8(i) and Theorem~6.9,
pp.~108--109]{Villani2009OptimalTransport} with $p=2$.

\begin{lemma}
\label{lem:characterization-of-w2-convergence}
Let $(E,d)$ be a Polish metric space, fix $x_0\in E$, and let $\mu_n,\mu\in\mathcal P_2(E)$. Then $\mu_n\to\mu$ in $\mathcal W_2$ if and only if
\[
 \mu_n\Rightarrow\mu
 \qquad\text{and}\qquad
 \int_E d(x,x_0)^2\,\dd\mu_n(x)
 \longrightarrow
 \int_E d(x,x_0)^2\,\dd\mu(x).
\]
\end{lemma}

\begin{proof}[Proof of Proposition \ref{prop:hilbert-gaussian-short-dirichlet}]
We first prove finite-dimensional convergence. Fix \(\Lambda_1,\ldots,\Lambda_d\in H^*\) and \(z_1,\ldots,z_d\in\mathbb C\), and put
\[
 Z_T
 :=
 \sum_{\nu=1}^dz_\nu\Lambda_\nu(D_T)
 =
 \sum_{p\in\mathcal N_T}c_{p,T}p^{-it},
 \qquad
 c_{p,T}:=
 \sum_{\nu=1}^dz_\nu\Lambda_\nu(a_{p,T}).
\]
Assumption (1) gives $\max_p|c_{p,T}|\to0$, while assumption (2) gives
\[
 S_{2,T}:=\sum_p|c_{p,T}|^2
 \longrightarrow
 \E\left|
 \sum_{\nu=1}^dz_\nu\Lambda_\nu(\mathrev{\mathcal Y})
 \right|^2
 =:\sigma^2.
\]
Hence, we have
\[
 S_{4,T}:=\sum_p|c_{p,T}|^4
 \leq
 \left(\max_p|c_{p,T}|^2\right)S_{2,T}
 \longrightarrow0.
\]
By Lemma \ref{lem:mu-asymptotic-mixed-moments}, for fixed non-negative integers \(r,q\),
\begin{align*}
\E_{\mu_T}Z_T^r\overline{Z_T}^{q}
 &=
 \mathbf 1_{\{r=q\}}
 \sum_{\substack{(m_p)_p\\\sum_pm_p=r}}
 \left(\frac{r!}{\prod_pm_p!}\right)^2
 \prod_p|c_{p,T}|^{2m_p}+o(1).
\end{align*}
For \(r\geq2\), the terms with some \(m_p\geq2\) have total size $\ll_r S_{4,T}(1+S_{2,T})^{r-2}$. The combinatorial identity therefore gives
\[
 \E_{\mu_T}Z_T^r\overline{Z_T}^{q}
 =
 \mathbf 1_{\{r=q\}}r!S_{2,T}^r
 +O_r\left(S_{4,T}(1+S_{2,T})^{r-2}\right)+o(1)
 \longrightarrow \mathbf 1_{\{r=q\}}r!\sigma^{2r}
\]
These are the mixed moments of the proper complex Gaussian variable \(\sum_\nu z_\nu\Lambda_\nu(\mathrev{\mathcal Y})\). The complex Cram\'er--Wold argument and the fact that the Gaussian distribution is uniquely determined by its moments therefore give
\[
 \bigl(\Lambda_1(D_T),\ldots,\Lambda_d(D_T)\bigr)
 \Longrightarrow
 \bigl(\Lambda_1(\mathrev{\mathcal Y}),\ldots,\Lambda_d(\mathrev{\mathcal Y})\bigr).
\]
We next prove tightness in \(H\) by finite-dimensional approximation. Let \((e_j)_{j\geq1}\) be an orthonormal basis of \(H\), let \(P_J\) be the orthogonal projection onto \(\operatorname{span}\{e_1,\ldots,e_J\}\), and put \(X_T:=\max\mathcal N_T\). Corollary \ref{lem:hilbert-mv-short-dirichlet-higher} gives
\[
 \E_{\mu_T}\|(I-P_J)D_T\|_H^2
 =\left(1+O\left(\frac{X_T}{T}\right)\right)
 \sum_{p\in\mathcal N_T}\|(I-P_J)a_{p,T}\|_H^2.
\]
Using Parseval's identity, assumption (1), and convergence of covariance for the coordinate functionals, we obtain
\begin{align*}
 \lim_{T\to\infty}
 \E_{\mu_T}\|(I-P_J)D_T\|_H^2
 &=
 \E\|(I-P_J)\mathrev{\mathcal Y}\|_H^2.
\end{align*}
Since \(\mathrev{\mathcal Y}\in L^2(\Omega;H)\), $\E\|(I-P_J)\mathrev{\mathcal Y}\|_H^2$ converges to $0$ as $J\to\infty$. Hence
\[
 \lim_{J\to\infty}\lim_{T\to\infty}
 \E_{\mu_T}\|(I-P_J)D_T\|_H^2=0.
\]
The finite-dimensional projections \(P_JD_T\) are tight by the finite-dimensional convergence already proved. Hence, the preceding finite-rank approximation proves tightness of \(D_T\) in \(H\). Together with the convergence of all finite-dimensional distributions, this gives
\[
 D_T\Longrightarrow \mathrev{\mathcal Y}
 \qquad\text{in }H.
\]
Finally, Corollary \ref{lem:hilbert-mv-short-dirichlet-higher}, together with assumption (1), gives
\[
 \E_{\mu_T}\|D_T\|_H^2
 =\left(1+O\left(\frac{X_T}{T}\right)\right)
 \sum_{p\in\mathcal N_T}\|a_{p,T}\|_H^2
 \longrightarrow
 \E\|\mathrev{\mathcal Y}\|_H^2.
\]
Lemma \ref{lem:characterization-of-w2-convergence}, applied with $E=H$ and $x_0=0$, now upgrades the weak convergence and convergence of the second moments of the norms to convergence in $\mathcal W_2(H)$.
\end{proof}
Finally, we prove \eqref{eq:joint-under-mu}. \mathrev{Write $\Psi_u(h):=e^{-ihu}-\mathbf{1}_{u\leq 1}$.} Write
\begin{align}
 A_T:=
 \sum_{\Delta_T\log p\leq1}
 \frac{p^{-it}}{\sqrt p}
 \widehat {\mathrev{G}}\left(
\mathrev{-}{\mathrev{\eta_T}\log p}
 \right),
 \qquad B_T=
 \sum_p\sum_{j\geq2}
 \frac{p^{-ijt}}{jp^{j/2}}
 \widehat {\mathrev{G}}\left(
\mathrev{-}{j\mathrev{\eta_T}\log p}
 \right).
\end{align}
Since the second moment of $B_T$ is $O(1)$, it is negligible after dividing by $\sqrt{\ell_T}$, and we may replace $C_{T,{\mathrev{G}}}$ by $A_T$. Consider the Hilbert space $H_{\text {joint}}=\mathbb{C} \oplus H^{-s}(\R)$, equipped with the inner product $ \bigl\langle(z,f),(w,g)\bigr\rangle
 :=
 z\overline w+\langle f,g\rangle_{H^{-s}(\R)}$. We apply Proposition \ref{prop:hilbert-gaussian-short-dirichlet} to $H_{\text {joint}}$, with coefficients
\[
 \mathbf a_{p,T}
 :=
 \left(c_{p,T}
,a_{p,T} \right),\qquad  c_{p,T}:=\frac{\mathbf 1_{\{\Delta_T\log p\leq1\}}}{\sqrt{p\ell_T}}
 \widehat {\mathrev{G}}\left(\mathrev{-}{\mathrev{\eta_T}\log p}
 \right),\quad a_{p,T}
 :=
 \frac{\widehat {\mathrev{G}}\left(\mathrev{-}\mathrev{\eta_T}\log p\right)}{\sqrt p}
  w\Psi_{\Delta_T\log p}.
\]
Then, $$\sum_p \mathbf{a}_{p, T} p^{-i t}=\left(\frac{A_T}{\sqrt{\ell_T}}, w \mathcal{P}_T\right) .$$ We note that Remark \ref{shortdirichletremark} ensures this sum is over a finite set containing primes of size at most $T^{o(1)}$. For condition (1) of Proposition \ref{prop:hilbert-gaussian-short-dirichlet}, Lemma \ref{lem:log-modes} gives $\max_p\|a_{p,T}\|_{H^{-s}(\R)}\to 0$ while $\max_p|c_{p,T}|\ll\ell_T^{-1/2}\to 0$. Hence, we have
\[
\max_p\|\mathbf a_{p,T}\|_{H_{\rm joint}}
\leq \max_p|c_{p,T}|+\max_p\|a_{p,T}\|_{H^{-s}(\R)}
\longrightarrow0.
\]
It remains to identify the limiting covariance, for which we need the following lemma.

\begin{lemma}
\label{lem:log-prime-measure}
Suppose $\mathrev{\Delta_T>0\text{ and }}\Delta_T\mathrev{\to} 0$. Let $f_T,f:(0,\infty)\to\mathbb C$ be a family of piecewise continuous functions on every compact interval such that
\begin{enumerate}
\item $f_T\to f$ locally uniformly on $(0,\infty)$;
\item there exist $\alpha,\beta>0$ such that, uniformly in $T$, $$|f_T(u)|\ll \min\{u^{-\alpha},u^\beta\} .$$
\end{enumerate}
Then,
\[
 \lim_{T\to\infty}
 \sum_p \frac{f_T(\Delta_T\log p)}{p}
 =
 \int_0^\infty f(u)\,\frac{du}{u}.
\]
\end{lemma}
\begin{proof}
The relevant expressions on both sides are convergent under the assumptions. We first control the contribution near $0$. For $0<\eta\leq1$, Mertens' theorem and partial summation give, uniformly in $T$,
\begin{align}
 \sum_{\Delta_T\log p\leq\eta}
 \frac{|f_T(\Delta_T\log p)|}{p}
 &\ll
 \Delta_T^\beta
 \sum_{p\leq \exp(\eta/\Delta_T)}
 \frac{(\log p)^\beta}{p}
 \ll_\beta \eta^\beta.
 \label{eq:prime-sum-small-u}
\end{align}
We next control the contribution at infinity. Let $A\geq1$ and divide the range $\Delta_T\log p>A$ into the dyadic intervals $I_m:=\{p: 2^mA<\Delta_T\log p\leq2^{m+1}A\}$ for $m\geq 0$. Mertens' theorem implies, uniformly in $T$, that
\begin{align}
 \sum_{\Delta_T\log p>A}
 \frac{|f_T(\Delta_T\log p)|}{p}=\sum_{m\geq 0}\sum_{p\in I_m} \frac{|f_T(\Delta_T\log p)|}{p}
 &\ll
 \sum_{m\geq0}(2^mA)^{-\alpha}
 \ll_\alpha A^{-\alpha}.
 \label{eq:prime-sum-large-u}
\end{align}
It remains to consider a fixed compact subinterval of $(0,\infty)$. Fix $0<\eta<1<A$, and choose $\chi_{\eta,A}\in C_c((0,\infty))$ such that $ 0\leq\chi_{\eta,A}\leq1,$ $\chi_{\eta,A}=1\ \text{on }[\eta,A],$ and the support of $\chi_{\eta,A}$ is contained in $ [\eta/2,2A]$. Since Mertens' theorem gives 
\begin{align*}
 \sum_{a<\Delta_T\log p\leq b}\frac1p=
 \log\frac ba+o(1)
 \longrightarrow
 \int_a^b\frac{\dd u}{u},
\end{align*}
 the locally finite measure $\sum_p\frac1p\,\delta_{\Delta_T\log p}$ converges to the measure $\nu(\dd u):=\frac{\dd u}{u}$ vaguely. Since $f\chi_{\eta,A}$ is bounded and compactly supported, and only discontinuous at a set of measure zero under $\nu$, the Portmanteau theorem gives
\[
 \sum_p
 \frac{
 f(\Delta_T\log p)
 \chi_{\eta,A}(\Delta_T\log p)
 }{p}
 \longrightarrow
 \int_0^\infty
 f(u)\chi_{\eta,A}(u)\,\frac{du}{u}.
\]
Since $f_T\to f$ uniformly on $[\eta/2,2A]$, it follows from Mertens' theorem that
\begin{align*}
 \left|
 \sum_p
 \frac{
 \bigl(f_T(\Delta_T\log p)-f(\Delta_T\log p)\bigr)
 \chi_{\eta,A}(\Delta_T\log p)
 }{p}
 \right|\leq
 \sup_{\eta/2\leq u\leq2A}|f_T(u)-f(u)|
 \sum_{\eta/2\leq\Delta_T\log p\leq2A}\frac1p
 \longrightarrow0.
\end{align*}
Therefore,
\[
 \sum_p
 \frac{
 f_T(\Delta_T\log p)
 \chi_{\eta,A}(\Delta_T\log p)
 }{p}
 \longrightarrow
 \int_0^\infty
 f(u)\chi_{\eta,A}(u)\,\frac{du}{u}.
\]
Combining this convergence with \eqref{eq:prime-sum-small-u} and \eqref{eq:prime-sum-large-u}, we obtain
\[
 \limsup_{T\to\infty}
 \left|
 \sum_p\frac{f_T(\Delta_T\log p)}p
 -
 \int_0^\infty f(u)\,\frac{du}{u}
 \right|
 \ll_{\alpha,\beta}
 \int_{[A,\infty)\cup[0,\eta]} |f(u)|\,\frac{du}{u}+\eta^\beta+A^{-\alpha}\ll_{\alpha,\beta} \eta^\beta+A^{-\alpha}.
\]
Letting $\eta\downarrow0$ and then $A\to\infty$ proves the result.
\end{proof}
The above lemma and Lemma \ref{lem:log-modes}, together with the fact that $\widehat {\mathrev{G}}\left(\mathrev{-}\varepsilon_T^{\mathrev{1/2}}u\right)\to\widehat {\mathrev{G}}\left(0\right)=1$ locally uniformly, yield \[
 \sum_p\|a_{p,T}\|_{H^{-s}(\R)}^2
 \longrightarrow
 \int_0^\infty\frac{\left\|w\Psi_u\right\|_{H^{-s}(\R)}^2}{u}\,\dd u
 =
 \E\|w\mathcal G\|_{H^{-s}(\R)}^2.
\] Combining this with Proposition \ref{prop:scale-of-CT} and Lemma \ref{lem:CT-Gk-equivalence} gives
\begin{align*}
 \sum_{p}\left\|\mathbf{a}_{p, T}\right\|^2_{H_{\text {joint}}}
 &=\sum_{\Delta_T\log p\leq1}
 \frac{\left|\widehat {\mathrev{G}}(\mathrev{-}\mathrev{\eta_T}\log p)\right|^2}
 {p\ell_T}
 +\sum_p\|a_{p,T}\|_{H^{-s}(\R)}^2\\
 &\longrightarrow
 1+\E\|w\mathcal G\|_{H^{-s}(\R)}^2
 =\E\|(Z,w\mathcal G)\|_{H_{\text {joint}}}^2.
\end{align*}
Next, we turn to condition (2) of Proposition \ref{prop:hilbert-gaussian-short-dirichlet}. Every \(\Lambda,\Gamma\in H_{\rm joint}^*\) can be written uniquely as $ \Lambda(z,f)=\lambda z+\Lambda_H(f)$ and $\Gamma(z,f)=\mu z+\Gamma_H(f)$ for some \(\lambda,\mu\in\mathbb C\) and \(\Lambda_H,\Gamma_H\in(H^{-s}(\R))^*\). Consequently,
\begin{align}
 \sum_p\Lambda(\mathbf a_{p,T})
 \overline{\Gamma(\mathbf a_{p,T})}=
 \lambda\overline\mu\sum_p|c_{p,T}|^2+
 \lambda\sum_pc_{p,T}\overline{\Gamma_H(a_{p,T})}+
 \overline\mu\sum_p\overline{c_{p,T}}\Lambda_H(a_{p,T})+
 \sum_p\Lambda_H(a_{p,T})
 \overline{\Gamma_H(a_{p,T})}.
 \label{eq:joint-covariance-four-terms}
\end{align} By the verification of condition (1), $ \sum_p|c_{p,T}|^2
 \to 1$. For the first cross term, Lemma \ref{lem:log-modes} for $0\leq u\leq 1$ gives
\begin{align*}
 \left|
 \sum_pc_{p,T}\overline{\Gamma_H(a_{p,T})}
 \right|\ll
 \frac{\|\Gamma_H\|}{\sqrt{\ell_T}}
 \sum_{\Delta_T\log p\leq1}
 \frac{\Delta_T\log p}{p}\ll
 \frac{\|\Gamma_H\|}{\sqrt{\ell_T}}
 \longrightarrow0.
\end{align*}
The \mathrev{other} cross term tends to zero in the same way. Finally, by Lemma~\ref{lem:log-prime-measure}, we have \[
 \sum_p\Lambda_H(a_{p,T})\overline{\Gamma_H(a_{p,T})}
 \longrightarrow
 \int_0^\infty
 \Lambda_H(w\Psi_u)\overline{\Gamma_H(w\Psi_u)}
 \,\frac{\dd u}{u}=\E\left[\Lambda_H( w\mathcal G)\overline{\Gamma_H( w\mathcal G)}\right].
\]
Substituting this into \eqref{eq:joint-covariance-four-terms}, we obtain
\[
 \lim_{T\to\infty}
 \sum_p\Lambda(\mathbf a_{p,T})
 \overline{\Gamma(\mathbf a_{p,T})}
 =
 \E\left[
 \Lambda(Z,w\mathcal G)
 \overline{\Gamma(Z,w\mathcal G)}
 \right]
\]
This verifies condition (2). Proposition \ref{prop:hilbert-gaussian-short-dirichlet} gives \eqref{eq:joint-under-mu}.

\begin{proof}[Proof of Theorem \ref{thm:joint-convergence-meso}]
    We first verify the convergence in \eqref{eq:L2-limit-of-BM-int}. Near the origin, Lemma~\ref{lem:log-modes} gives
\[
 \int_0^1
 \frac{\|w(\cdot)(e^{-iu(\cdot)}-1)\|_{H^{-s}(\R)}^2}{u}
 \,\dd u
 \ll_s\int_0^1u\,\dd u<\infty.
\] For \(A>B\geq1\), the Hilbert-valued It\^o isometry and \eqref{eq:log-high-mode} yield
\[
 \E\left\| w(\cdot) \int_B^A\frac{e^{-i(\cdot)u}-\mathbf{1}_{u\leq 1}}{\sqrt u}\dd B_u^{\mathbb C}\right\|_{H^{-s}(\R)}^2
 =
 \int_B^A
 \frac{\|w(\cdot)e^{-iu(\cdot)}\|_{H^{-s}(\R)}^2}{u}\,\dd u
 \ll_s\int_B^A\frac{\dd u}{u(1+u)^{2s}}.
\]
The last integral tends to zero as \(A,B\to\infty\) because \(s>0\). Thus the candidate for the limit is Cauchy in the Hilbert space \(L^2(\Omega;H^{-s}(\R))\), and the convergence is preserved by taking the imaginary part. 

Now we turn to the joint convergence statement. \eqref{eq:mesoscopic-imaginary-smoothed-decomposition}, together with Proposition \ref{prop:mesoscopic-higher-prime-powers} and Lemma \ref{lem:CT-Gk-equivalence}, shows that \[ w(h) \left(\Im\log\zeta
 \left(s_{t+\Delta_Th}\right)-C^{\Im}_T\right)
 = w(h) \Im\mathcal P_T(h)
 +o_{L^2(H^{-s}(\R))}(1).\]
This, together with \mathrev{Lemma} \ref{lem:CT-Gk-equivalence}, shows that \eqref{eq:joint-convergence-meso} holds if and only if 
\begin{equation}
 \left(
 \frac{\Im C_{T,{\mathrev{G}}}}{\sqrt{\frac{1}{2}\ell_T}},
 w\Im\mathcal{P}_T
 \right)
 \longrightarrow
 (Z,w\mathcal G^{\Im})
 \qquad
 \text{in $\mathcal{W}_2$ distance on }
 \mathbb R\times H^{-s}(\R),
 \label{eq:joint-under-mu-imaginary}
\end{equation}
where \(Z\) is standard real Gaussian, independent of \(\mathcal G^{\Im}\). This follows from \mathrev{\eqref{eq:joint-under-mu}} and the fact that the map $(a,b)\mapsto (\sqrt2 \Im a, \Im b)$ is Lipschitz continuous and $\mathcal{W}_2$ convergence is preserved by Lipschitz maps. Theorem \ref{thm:joint-convergence-meso} then follows.
\end{proof}
\begin{remark}
    We also note that we are working with the full complex field in Proposition \ref{prop:mesoscopic-higher-prime-powers}, Lemma \ref{lem:CT-Gk-equivalence}, Proposition \ref{prop:scale-of-CT} and \eqref{eq:joint-under-mu}, which provide solid support for Conjecture \ref{conj:Re-log-zeta-field}.
\end{remark}

\section{Mesoscopic Linear Statistics of Zeros of The Zeta Function: Proof of Theorems \ref{prop:one-dimensional-weighted-zero-limit} and \ref{thm:multilinear-zeta-weighted}}
\label{sec:weighted-whole-line-tests}

\subsection{The one-dimensional weighted whole-line limit: Proof of Theorem \ref{prop:one-dimensional-weighted-zero-limit}}
\label{subsec:one-dimensional-weighted-zero-limit} 
For $f\in C^\infty_c(\R)$, let \(I(x)=[x,\infty)\) when \(x\geq0\) and \(I(x)=(-\infty,x]\) when \(x<0\). By the fundamental theorem of calculus, we have \begin{equation}
    \label{eq:integrate-by-part-1D} |f(x)|\leq\left|\int_{I(x)}f^\prime (\mathrev{y})\dd\mathrev{y}\right|\leq \int_{I(x)}\frac{(1+\mathrev{y}^2)|f^\prime(\mathrev{y})|}{1+\mathrev{y}^2}\dd\mathrev{y}\ll  \frac{\|(1+x^2)f'\|_{L^2(\mathbb R)}}{(1+|x|)^\frac{3}{2}}\leq \frac{ \|f\|_{\mathcal V_\sigma}}{(1+|x|)^\frac{3}{2}}.
\end{equation} Taking the supremum norm, we have \[
 \|f\|_{L^\infty(\mathbb R)}
 \ll
 \|(1+x^2)f'\|_{L^2(\mathbb R)}
 \leq
 \|f\|_{\mathcal V_\sigma}.
\] For a general $f\in \mathcal V_\sigma$, we could approximate it by a sequence of $ C^\infty_c(\R)$ functions $f_n$, and $f_n\to f$ uniformly on $\R$ as well. This implies $f$ has a $C_0(\R)$ representative, and the linear statistic \eqref{eq:mesoscopic-stat} is well-defined. For the later statements, we require the following lemma.
\begin{lemma}
\label{lem:weighted-rvm-identity}
For the weight $w$ defined above, set
\begin{equation*}
 U_{t,T}(x):=w(x)
 \left(
 \Im\log \zeta\left(s_{t+\Delta_Tx}\right)-C_T^{\Im}
 \right).
\end{equation*}
Then \(\widetilde\Xi_{t,L}\) is an almost surely well-defined element of \(\mathcal V_\sigma^*\), and
\begin{equation}
 \widetilde\Xi_{t,L}=\mathfrak DU_{t,T}+\mathcal E_{t,T}
 \quad\text{in }\mathcal V_\sigma^*,
 \label{eq:weighted-rvm-operator-identity}
\end{equation}
where uniformly for \(t\in[T,2T]\),
\begin{equation}
 \|\mathcal E_{t,T}\|_{\mathcal V_\sigma^*}
 \ll L^{-1}.
 \label{eq:weighted-rvm-operator-error}
\end{equation}
\end{lemma}

\begin{proof}
Let $N$ be the signed zero-counting function, normalized by $N(0)=0$ and taking at each jump the average of its two one-sided limits. Thus, with zeros counted with multiplicity,
\[
 N(u):=
 \begin{cases}
 \#\{\gamma:0\leq \gamma<u\}
 +\frac12\#\{\gamma=u\},&u\geq 0,\\
 -\#\{\gamma:u<\gamma<0\}
 -\frac12\#\{\gamma=u\},&u<0.
 \end{cases}
\]
The classical zero-count estimate $\#\{\gamma:y\leq\gamma<y+1\}\ll\log(2+|y|)$ implies, uniformly in \(m\in\mathbb Z\),
\begin{equation*}
 \Xi_{t,L}([m,m+1))
 \ll_T1+\log(e+|m|):=\ell_1(m)
\end{equation*}
Thus, for \(f\in\mathcal V_\sigma\),
\[
 \sum_\gamma|f(L(\gamma-t))|
 \leq\sum_{m\in\mathbb Z}
 \Xi_{t,L}([m,m+1))\sup_{[m,m+1)}|f|
 \ll_T\|f\|_{\mathcal V_\sigma}.
\]  Indeed, for the last inequality, using \eqref{eq:integrate-by-part-1D}, we have \begin{equation}
    \label{eq:bound-sum-ell-sup-f} \mathrev{\sum_{m\in\mathbb{Z}}\ell_1(m)\sup_{[m,m+1)}|f|}\ll \sum_{m\in\mathbb{Z}}\frac{\ell_1(m)}{(1+|m|)^{\frac{3}{2}}}\|f\|_{\mathcal V_\sigma}\ll \|f\|_{\mathcal V_\sigma}.
\end{equation}
Hence, we have \(\Xi_{t,L}\in\mathcal V_\sigma^*\) almost surely. Since $\widetilde {\Xi}_{t,L}$ only differs from $\Xi_{t,L}$ by a constant, the continuity of $f\mapsto \int f$ on $\mathcal V_\sigma$ yields $\widetilde {\Xi}_{t,L}\in \mathcal V_\sigma^*$ almost surely as well. We next prove the identity \eqref{eq:weighted-rvm-operator-identity} on \(C_c^\infty(\R)\) using \eqref{eq:positive-rvm-asymptotic}. Since the non-trivial zeros are invariant under complex conjugation, we may use the convention $S(-u)=-S(u)$ and extend $N$ to be an odd function on $\R$. For $u\neq0$, put
\[
 M_0(u):=\operatorname{sgn}(u)
 \left\{
 \frac{|u|}{2\pi}
 \left(\log\frac{|u|}{2\pi}-1\right)+\frac78
 \right\}
\]
and $M_0(0)=0$. Let $\chi\in C^\infty(\R)$ be even, with $\chi=0$ on $[-1,1]$ and $\chi=1$ outside $(-2,2)$, and define $M(u):=\chi(u)M_0(u)$. Then $M$ is smooth and odd, and it agrees with $M_0$ for $|u|\geq2$. Set $R:=N-M-S$. \eqref{eq:positive-rvm-asymptotic} and oddness of $N$ give $|R(u)|\ll(1+|u|)^{-1}$ uniformly on $\R$. Moreover, we have
\begin{align}
 M'(u)=\frac1{2\pi}\log\frac{|u|}{2\pi}, \qquad |u|\geq2.
 \label{eq:global-rvm-main-derivative}
\end{align}
Stieltjes integration by parts and the change of variables \(x=L(y-t)\) give
\begin{align}
 \langle\widetilde\Xi_{t,L},f\rangle=\int_{\R}f(x)
 \left(\frac1L M'\left(t+\frac xL\right)-\rho_T\right)\dd x-\int_{\R}S\left(t+\frac xL\right)f'(x)\dd x
 -\int_{\R}R\left(t+\frac xL\right)f'(x)\dd x.
 \label{eq:global-weighted-rvm-pairing}
\end{align}
\textcolor{black}{Since} $f\in \mathcal{V}_\sigma$, \(\int f'=0\). Therefore, the term with $S$ in \eqref{eq:global-weighted-rvm-pairing} is exactly
\[
 -\frac1\pi
 \left\langle
 U_{t,T},(1+x^2)f'
 \right\rangle
 =(\mathfrak DU_{t,T})(f).
\]
For the term involving $M$, \textcolor{black}{we divide} the integration region into the unit intervals \([m,m+1)\). \eqref{eq:global-rvm-main-derivative}, together with \textcolor{black}{standard estimates for logarithmic integrals}, \textcolor{black}{gives}
\begin{equation*}
 \int_m^{m+1}
 \left|\frac1L M'\left(t+\frac xL\right)-\rho_T\right|\,\dd x
 \ll\frac{\ell_1(m)}{L}
\end{equation*}
uniformly over $m\in\mathbb{Z}$. Applying this bound and \eqref{eq:bound-sum-ell-sup-f}, we have
\begin{align}
 \left|
 \int_{\R}f(x)
 \left(\frac1L M'\left(t+\frac xL\right)-\rho_T\right)\dd x
 \right|\ll L^{-1}\sum_{m\in\mathbb{Z}}\ell_1(m)\sup_{[m,m+1)}|f|
 \ll L^{-1}\|f\|_{\mathcal V_\sigma}.
 \label{eq:global-main-term-functional-bound}
\end{align} Finally, for the term involving $R$, using the bound $|R(u)|\ll(1+|u|)^{-1}$ and $t\in [T,2T]$, we have
\begin{align}
 \left|\int_{\R}R\left(t+\frac xL\right)f'(x)\,\dd x\right|
 \leq   \left\|w(\cdot)R\left(t+\frac{(\cdot)}{L}\right)\right\|_{L^2}\|f\|_{\mathcal V_\sigma}\ll \sqrt{T^{-2}+(TL)^{-3}}\|f\|_{\mathcal V_\sigma}.
 \label{eq:global-rvm-weighted-remainder-bound}
\end{align}
Combining \eqref{eq:global-weighted-rvm-pairing}, \eqref{eq:global-main-term-functional-bound}, and \eqref{eq:global-rvm-weighted-remainder-bound} proves \eqref{eq:weighted-rvm-operator-error} on the dense subspace \(C_c^\infty\), and hence on \(\mathcal V_\sigma\) by approximation.
\end{proof}

\begin{proof}[Proof of Theorem~\ref{prop:one-dimensional-weighted-zero-limit}]
We first take real-valued \(f,g\in C_c^\infty(\R)\). By the stochastic Fubini theorem and $\int f^\prime=0$, we have
\begin{equation}
 \langle\mathcal G,f'\rangle=
 \int_0^1\frac1{\sqrt u}
 \left(
 \int_{\R}
 f'(h)(e^{-ihu}-1)\,\dd h
 \right)\dd B_u^{\mathbb C}+
 \int_1^\infty\frac1{\sqrt u}
 \left(
 \int_{\R}
 f'(h)e^{-ihu}\,\dd h
 \right)\dd B_u^{\mathbb C}=i\int_0^\infty
 \sqrt u\,\widehat f(u)\,\dd B_u^{\mathbb C}
 \label{eq:pairing-G-with-f-prime}
\end{equation}
which is well-defined because $\int_{\mathrev{0}}^{\mathrev{\infty}} u|\widehat f(u)|^2\,\dd u<\infty.$ Hence, \eqref{eq:identification-of-the-field-with-integral} follows from \eqref{eq:weighted-derivative-operator-action}. For the covariance \eqref{eq:weighted-zero-field-covariance}, denote $ W_f:=\langle\mathcal G,f'\rangle$. The complex It\^o isometry and \eqref{eq:pairing-G-with-f-prime} give
\begin{align*}
 \E[W_f\overline{W_g}]=
 \int_0^\infty
 \left(i\sqrt u\widehat f(u)\right)
 \overline{\left(i\sqrt u\widehat g(u)\right)}
 \dd u =
 \int_0^\infty
 u\widehat f(u)\overline{\widehat g(u)}\dd u,\qquad  \E[W_fW_g]=0.
\end{align*}
It follows from \eqref{eq:identification-of-the-field-with-integral} that
\begin{equation*}
 \E[\mathcal Z(f)\mathcal Z(g)]
 =
 \frac1{2\pi^2}
 \operatorname{Re}
 \int_0^\infty
 u\,\widehat f(u)\overline{\widehat g(u)}\,\dd u= \frac1{4\pi^2}
 \int_{\R}|u|
 \widehat f(u)\overline{\widehat g(u)}\dd u.
\end{equation*}
In particular, if we take $f=g$ above, Plancherel's theorem, together with the fact that $\|f\|_{H^1(\mathbb R)}
\ll \|f\|_{\mathcal V_\sigma}$, shows the map $f\mapsto\mathcal Z(f)$ is continuous from \(\mathcal V_\sigma\) into \(L^2(\Omega)\). Finally, for arbitrary real-valued \(f,g\in\mathcal V_\sigma\), \textcolor{black}{approximating} them by real-valued sequences \(f_n,g_n\in C_c^\infty(\R)\) \textcolor{black}{shows that} the same covariance formula holds for all real-valued \(f,g\in\mathcal V_\sigma\). The convergence \eqref{eq:one-dimensional-weighted-zero-field-convergence}
follows from the assertion on the second marginal of \eqref{eq:joint-convergence-meso}, Lemma \ref{lem:weighted-rvm-identity}, and the continuity of \(\mathfrak D\).
\end{proof}

\subsection{Weighted multidimensional and multilinear statistics: Proof of Theorem \ref{thm:multilinear-zeta-weighted}}
\label{subsec:weighted-multidimensional-statistics}
We first show that every $F\in \mathfrak X_{k,\sigma}$ admits a $C_0(\R^k)$ representative. Indeed, following the argument in \eqref{eq:integrate-by-part-1D}\textcolor{black}{, put} \({H(x):=W_{[k]}(x)\partial_{[k]}F(x)}\)\textcolor{black}{. Repeated} use of the fundamental theorem of calculus gives 
\[
| F(x)|=\left|\int_{I(x_1)}\cdots\int_{I(x_k)}
 H(y)\prod_{j=1}^k\frac{\dd y_j}{1+y_j^2}\right|\leq \|H\|_{L^2}
 \prod_{j=1}^k
 \left(
 \int_{I(x_j)}\frac{\dd y}{(1+y^2)^2}
 \right)^{\frac{1}{2}}\ll\|H\|_{H^{\sigma}_{\text{mix}}(\R^k)}\prod^k_{j=1}(1+|x_j|)^{-\frac{3}{2}}.
\] Taking the supremum norm gives $ \|F\|_{L^\infty(\mathbb R^k)}
 \ll_k
 \|F\|_{\mathfrak X_{k,\sigma}}.$ The same approximation argument using $C^\infty_c(\R^k)$ functions shows that $F$ has a $C_0(\R^k)$ representative, and so does every $F_A$. Then, we show the sum in \eqref{eq:weighted-ordinary-multilinear-statistic} is well defined. For $m=(m_1,\ldots, m_k)\in\mathbb Z^k$, let $Q_m:=m+[0,1)^k$ and $\ell_k(m)=\prod_{1\leq j\leq k}\ell_1(m_j)$. Taking \textcolor{black}{the} supremum over each cube and summing, we obtain
\begin{align*}
 \sum_{\gamma_1,\ldots,\gamma_k}
 \left|F\bigl(L(\gamma_1-t),\ldots,L(\gamma_k-t)\bigr)\right| &\leq 
 \sum_{m\in\mathbb Z^k}\sup_{Q_m}|F|
 \prod_{j=1}^k\Xi_{t,L}([m_j,m_j+1))\ll_T
 \sum_{m\in\mathbb Z^k}\ell_k(m)\sup_{Q_m}|F|\\
 &\ll_{\mathrev{k}}\|H\|_{H^{\sigma}_{\text{mix}}(\R^k)}
\sum_{m\in\mathrev{\mathbb Z^k}}\prod_{j=1}^k
 \frac{\ell_1(m_j)}{(1+|m_j|)^{\frac{3}{2}}}\ll_{\mathrev{k}}  \|F\|_{\mathfrak X_{k,\sigma}}.
\end{align*}
Thus \eqref{eq:weighted-ordinary-multilinear-statistic} converges absolutely. For every \mathrev{integer} \(r\geq1\), since the tensor-power map $V\longmapsto V^{\otimes r}$ is continuous from $\mathcal V_\sigma^*$ to $\left(\mathcal V_\sigma^*\right)^{\widehat\otimes_2r}$, by the continuous mapping theorem and Theorem~\ref{prop:one-dimensional-weighted-zero-limit}, jointly for the finitely many nonempty \(A\subseteq[k]\),
\begin{equation}\label{eq:tensor-convergence-unpaired}
     \widetilde\Xi_{t,L}^{\otimes|A|}
 \Longrightarrow\mathcal Z^{\otimes|A|}
 \quad\text{in }
 \left(\mathcal V_\sigma^*\right)^{\widehat\otimes_2|A|}.
\end{equation}
For finite sums of tensor products of functions in $C_c^\infty(\R)$, the Hilbert tensor norm satisfies
\[
 \|F_A\|_{\mathcal V_\sigma^{\widehat\otimes_2|A|}}
 =
 \|W_A\partial_AF_A\|_{H^\sigma_{\rm mix}(\R^A)}
 \leq\|F\|_{\mathfrak X_{k,\sigma}}.
\]
Approximating $F$ by $C_c^\infty(\R^k)$ elements gives $F_A\in\mathcal V_\sigma^{\widehat\otimes_2|A|}$.
\textcolor{black}{Pairing} the convergence \eqref{eq:tensor-convergence-unpaired} \textcolor{black}{with} $F_A$ proves \eqref{eq:weighted-all-centered-tensor-limits}. Absolute convergence and Fubini's theorem give the exact identity
\begin{equation}
 S_k(L,t;F)
 =\sum_{A\subseteq[k]}\rho_T^{k-|A|}
 \left\langle
 \widetilde\Xi_{t,L}^{\otimes|A|},F_A
 \right\rangle=\rho_T^kF_\varnothing+ \rho_T^{k-1}\langle\widetilde\Xi_{t,L},H_F\rangle+\sum_{A\subseteq[k],|A|\geq 2}\rho_T^{k-|A|}
 \left\langle
 \widetilde\Xi_{t,L}^{\otimes|A|},F_A
 \right\rangle.
 \label{eq:weighted-exact-centered-expansion}
\end{equation}
For every \(|A|\geq2\), the bracket in \eqref{eq:weighted-exact-centered-expansion} is tight by
\eqref{eq:weighted-all-centered-tensor-limits}, while its coefficient after division by \(\rho_T^{k-1}\) is \(\rho_T^{1-|A|}\to0\). This proves \eqref{eq:weighted-leading-multilinear-limit}. Finally, \eqref{eq:weighted-leading-multilinear-variance} follows from \eqref{eq:weighted-zero-field-covariance}.

\qed

\appendix
\section{Estimates in Sobolev Spaces}

\begin{lemma}
\label{lem:negative-sobolev-multiplier}
\mathrev{Let $s>0$.}  For $0<\varepsilon\leq1$ and $f\in L^2(\R)$,
\[
  \|f-{\mathrev{G}}^\varepsilon*f\|_{H^{-s}(\R)}
  \ll_{s,{\mathrev{G}}}\varepsilon^{\mathrev{\min\{s,1\}}}\|f\|_{L^2(\R)}.
\]
\end{lemma}

\begin{proof}
\mathrev{The unit mass gives $\widehat {\mathrev{G}}(0)=1$.}  Taylor's theorem around zero, together with $|\widehat {\mathrev{G}}|\leq\|{\mathrev{G}}\|_{L^1}$ away from zero, yields $ |1-\widehat {\mathrev{G}}(\eta)|\ll_{{\mathrev{G}}}
  \min(1,\mathrev{|\eta|})$. \mathrev{Splitting} at $|\xi|=\varepsilon^{-1}$ gives
\[
  (1+|\xi|^2)^{-s}
  |1-\widehat {\mathrev{G}}(\varepsilon\xi)|^2
  \ll_{s,{\mathrev{G}}}\varepsilon^{\mathrev{2\min\{s,1\}}}.
\]
Moreover, $\widehat{{\mathrev{G}}^\varepsilon*f}(\xi)
=\widehat {\mathrev{G}}(\mathrev{\varepsilon\xi})\widehat f(\xi)$. Therefore, Plancherel's theorem gives
\begin{align*}
  \|f-{\mathrev{G}}^\varepsilon*f\|_{H^{-s}}^2=\frac1{2\pi}\int_\R(1+|\xi|^2)^{-s}
    |1-\widehat {\mathrev{G}}(\mathrev{\varepsilon\xi})|^2
    |\widehat f(\xi)|^2\,\dd\xi\ll_{s,{\mathrev{G}}}\varepsilon^{\mathrev{2\min\{s,1\}}}\|f\|_{L^2}^2.
\end{align*}
\end{proof}

\begin{lemma}
\label{lem:higher-oscillatory-mode-estimates}
Let \(q\geq0\) be an integer. Uniformly for \(u\geq0\),
\begin{align}
 \|w(\cdot)e^{-iu(\cdot)}\|_{H^q(\R)}
 &\ll_q(1+u)^q,
 \label{eq:higher-single-mode}\\
 \left\|w(\cdot)\left(e^{-iu(\cdot)}-1\right)\right\|_{H^q(\R)}^2
 &\ll_q u^2(1+u)^{2(q-1)_{+}}.
 \label{eq:higher-single-mode-1}
\end{align}
\end{lemma}

\begin{proof}
Leibniz's rule and \(\|w^{(b)}\|_{L^2(\R)}\ll_b1\) give
\(\|\partial_h^\ell(we^{-iu(\cdot)})\|_{L^2(\R)}
\ll_\ell(1+u)^\ell\), proving \eqref{eq:higher-single-mode}.
For the centered mode, separate the term with no derivative on the
exponential and use
\(\lvert e^{-iuh}-1\rvert\leq\min\{2,u|h|\}\) to obtain
\[
 \sum_{\ell=0}^q\left\|\partial_h^\ell
 \left(w(h)(e^{-iuh}-1)\right)\right\|_{L^2(\R)}^2
 \ll_q u^2+\sum_{a=1}^qu^{2a}
 \ll_q u^2(1+u)^{2(q-1)_+}.
\]
This proves \eqref{eq:higher-single-mode-1}.
\end{proof}

\begin{lemma}
\label{lem:log-modes}
For every \(r\geq0\), 
\begin{align}
  \left\|w(\cdot)e^{-iu(\cdot)}\right\|_{H^{-r}(\R)}
  &\ll_r(1+u)^{-r}, &&u\geq1,
\label{eq:log-high-mode}\\
  \left\|w(\cdot)\left(e^{-iu(\cdot)}-1\right)\right\|_{H^{-r}(\R)}
  &\ll_r u, &&0<u\leq1.
\notag
\end{align}
\end{lemma}
\begin{proof}
We have \(\widehat w(\xi)=\pi e^{-|\xi|}\). Splitting the defining Sobolev integral for \(\|w e^{-iu(\cdot)}\|_{H^{-r}(\R)}^2\) into \(\{|\xi+u|\leq u/2\}\) and its complement gives \(O_r((1+u)^{-2r})\). This proves \eqref{eq:log-high-mode} for every real \(r\geq0\), without an integer-order reduction. Finally,
\[
  \left\|\frac{e^{-iu(\cdot)}-1}{{1+(\cdot)^2}}\right\|_{H^{-r}(\R)}
  \leq  \left\|\frac{e^{-iu(\cdot)}-1}{{1+(\cdot)^2}}\right\|_{L^2(\R)}
  \leq u\left\|\frac{h}{1+h^2}\right\|_{L^2(\R)}.
\]
\end{proof} 
\section{Montgomery--Vaughan Estimates in Hilbert Space}
\label{sec:appendix-montgomery-vaughan}

\begin{lemma}
\label{lem:hilbert-montgomery-vaughan}
Let \(H\) be a complex Hilbert space, let \(N\geq2\), and let \(a_1,\ldots,a_N\in H\).  If \(\lambda_1,\ldots,\lambda_N\) are distinct real numbers and
\[
 \delta_n:=\min_{\substack{1\leq m\leq N\\m\neq n}}
 |\lambda_n-\lambda_m|,
\]
then, uniformly for \(A\in\R\) and \(T>0\),
\begin{equation*}
 \frac{1}{T}\int_A^{A+T}
 \left\|\sum_{n\leq N}a_ne^{-it\lambda_n}\right\|_H^2\,\dd t
 =
 \sum_{n\leq N}\|a_n\|_H^2
 +
 O\left(\frac{1}{T}
 \sum_{n\leq N}\delta_n^{-1}\|a_n\|_H^2\right).
\end{equation*}
The implied constant is absolute.
\end{lemma}

\begin{proof}
The scalar Montgomery--Vaughan mean-value estimate \cite{MontgomeryVaughan1974} gives
\[
 \int_A^{A+T}
 \left|\sum_{n\leq N}c_ne^{-it\lambda_n}\right|^2\,\dd t
 =
 T\sum_{n\leq N}|c_n|^2
 +
 O\left(\sum_{n\leq N}\delta_n^{-1}|c_n|^2\right).
\]
Choose an orthonormal basis \(e_1,\ldots,e_d\) of the span of the vectors \(a_n\), write \(a_n=\sum_{j=1}^dc_{n,j}e_j\), apply the scalar estimate to each coordinate, and sum over \(j\).  Since \(\sum_j|c_{n,j}|^2=\|a_n\|_H^2\), this proves the assertion.
\end{proof}

\begin{lemma}
\label{lem:hilbert-mv-higher-moments}
Let \(H\) be a complex Hilbert space and let \(S(t):=\sum_{n\leq N}a_ne^{-it\lambda_n}\), where \(\mathrev{a_n\in H}\) and the \(\lambda_n\)'s are \mathrev{distinct real numbers}.  For a positive integer \(k\), put
\[
 \Sigma_k
 :=
 \left\{\lambda_{n_1}+\cdots+\lambda_{n_k}:
 1\leq n_1,\ldots,n_k\leq N\right\},
\]
and, for \(\omega\in\Sigma_k\), put
\[
 b_\omega
 :=
 \sum_{\substack{n_1,\ldots,n_k\leq N\\
 \lambda_{n_1}+\cdots+\lambda_{n_k}=\omega}}
 a_{n_1}\otimes\cdots\otimes a_{n_k},
 \qquad
 \delta_\omega
 :=
 \min_{\substack{\omega'\in\Sigma_k\\\omega'\neq\omega}}
 |\omega-\omega'|,
\]
with \(\delta_\omega^{-1}=0\) when \(\Sigma_k=\{\omega\}\).  Then, uniformly for \(A\in\R\) and \(T>0\),
\begin{equation}
 \frac1T\int_A^{A+T}\|S(t)\|_H^{2k}\,\dd t
 =
 \sum_{\omega\in\Sigma_k}\|b_\omega\|^2
 +
 O\left(\frac1T\sum_{\omega\in\Sigma_k}
 \delta_\omega^{-1}\|b_\omega\|^2\right).
 \label{eq:hilbert-mv-higher}
\end{equation}
\end{lemma}

\begin{proof}
The case $|\Sigma_k|=1$ is immediate. For $|\Sigma_k|>1$, in the Hilbert tensor product \(H^{\widehat\otimes_2 k}\),
\[
 \|S(t)\|_H^{2k}
 =
 \left\|S(t)^{\otimes k}\right\|^2
 =
 \left\|\sum_{\omega\in\Sigma_k}b_\omega e^{-it\omega}\right\|^2.
\]
Apply Lemma \ref{lem:hilbert-montgomery-vaughan} to the last Dirichlet polynomial.
\end{proof}

\begin{corollary}
\label{lem:hilbert-mv-short-dirichlet-higher}
For each \(T\), let \(\mathcal N_T\subset\mathbb N_{>0}\) be a non-empty finite set and put \(X_T:=\max\mathcal N_T\).  Suppose \(X_T=T^{o(1)}\). Let $H$ be a complex Hilbert space and let \(a_{n,T}\in H\). Fix \mathrev{an integer} \(k\geq1\)\textcolor{black}{. Then}
\begin{align}
 \E_{\mu_T}\left\|\sum_{n\in\mathcal N_T}
 a_{n,T}n^{-it}\right\|_H^{2k}
 &=
 \left(1+O\left(\frac{X_T^k}{T}\right)\right)
 \sum_{\substack{n_1,\ldots,n_k\in\mathcal N_T\\
 m_1,\ldots,m_k\in\mathcal N_T}}
 \mathbf 1_{\{n_1\cdots n_k=m_1\cdots m_k\}}
 \prod_{j=1}^k\langle a_{n_j,T},a_{m_j,T}\rangle_H.
 \label{eq:hilbert-mu-asymptotic-2k}
\end{align}
In particular, the multiplicative error is \(1+o(1)\).
\end{corollary}

\begin{proof}
Apply Lemma \ref{lem:hilbert-mv-higher-moments} with \(\lambda_n=\log n\). For two integers $r=n_1\cdots n_k$ and $r^\prime=m_1\cdots m_k$ where $n_j, m_j$ are all chosen in $\mathcal N_T$ such that \(r\neq r'\), we have
\[
 |\log r-\log r'|
 \geq\frac{|r-r'|}{\max\{r,r'\}}
 \geq X_T^{-k}.
\]
Thus \(\delta_\omega^{-1}\leq X_T^k\), and \eqref{eq:hilbert-mv-higher} gives \eqref{eq:hilbert-mu-asymptotic-2k}.
\end{proof}

\begin{lemma}
\label{lem:mu-asymptotic-mixed-moments}
Let \(\mathcal P_T\) be a non-empty finite set of primes with \(X_T:=\max\mathcal P_T=T^{o(1)}\), and let
\[
 Z_T(t):=\sum_{p\in\mathcal P_T}c_{p,T}p^{-it},
 \qquad
 \sum_{p\in\mathcal P_T}|c_{p,T}|^2=O(1).
\]
For every fixed \textcolor{black}{pair of} non-negative integers \(r,q\),
\begin{align*}
 \E_{\mu_T}Z_T^r\overline{Z_T}^{\,q}
 &=
 \mathbf 1_{\{r=q\}}
 \sum_{\substack{(m_p)_{p\in\mathcal P_T}\\\sum_pm_p=r}}
 \left(\frac{r!}{\prod_pm_p!}\right)^2
 \prod_{p\in\mathcal P_T}|c_{p,T}|^{2m_p}
 +o(1).
\end{align*}
\end{lemma}

\begin{proof}
The case \(r=q=0\) is immediate. When \(r=q\geq1\), Corollary \ref{lem:hilbert-mv-short-dirichlet-higher} gives the stated diagonal. Moreover,
\[
 \sum_{\substack{(m_p)_{p\in\mathcal P_T}\\\sum_pm_p=r}}
 \left(\frac{r!}{\prod_pm_p!}\right)^2
 \prod_{p\in\mathcal P_T}|c_{p,T}|^{2m_p}
 \leq r!\left(\sum_{p\in\mathcal P_T}|c_{p,T}|^2\right)^r
 =O_r(1).
\]
Thus the multiplicative error in \eqref{eq:hilbert-mu-asymptotic-2k} is \(o(1)\) in absolute value. It remains to take \(r\neq q\). Expanding the mixed moment gives
\begin{align*}
 \E_{\mu_T}Z_T^r\overline{Z_T}^{q}
 &=
 \sum_{\substack{p_1,\ldots,p_r\in\mathcal P_T\\
 q_1,\ldots,q_q\in\mathcal P_T}}
 c_{p_1,T}\cdots c_{p_r,T}
 \overline{c_{q_1,T}\cdots c_{q_q,T}}\,
 \frac1T\int_T^{2T}
 \left(\frac{p_1\cdots p_r}{q_1\cdots q_q}\right)^{-it}
 \,\dd t.
\end{align*}
By unique factorization, \(p_1\cdots p_r\neq q_1\cdots q_q\). Put \(R:=\max\{r,q\}\). For every tuple in the last sum,
\[
 \left|
 \frac1T\int_T^{2T}
 \left(\frac{p_1\cdots p_r}{q_1\cdots q_q}\right)^{-it}
 \,\dd t
 \right|
 \ll\frac{X_T^R}{T}.
\]
Also, by Cauchy--Schwarz,
\[
 \sum_{p\in\mathcal P_T}|c_{p,T}|
 \leq|\mathcal P_T|^{1/2}
 \left(\sum_{p\in\mathcal P_T}|c_{p,T}|^2\right)^{1/2}
 \ll X_T^{1/2}.
\]
Hence the mixed moment satisfies
\[
 \E_{\mu_T}Z_T^r\overline{Z_T}^{q} \ll_{r,q}\frac{X_T^R}{T}
 \left(\sum_{p\in\mathcal P_T}|c_{p,T}|\right)^{r+q}
 \ll_{r,q}\frac{X_T^{R+(r+q)/2}}T
 =T^{-1+o(1)}=o(1).
\]
\end{proof}

\section{More on Remark \ref{rm:equivalence-conj-1.3-1.4}}
\label{sec:equivalence}
In this appendix we will give a brief description of how \textcolor{black}{Conjectures} \ref{conj:Re-log-zeta-field} and \eqref{eq:zero-density-estimate} are equivalent. The assertion \eqref{eq:marco-conjecture} of Conjecture~\ref{conj:Re-log-zeta-field} implies \eqref{eq:zero-density-estimate} where all zeros are counted with multiplicity.
Indeed, choose a real-valued \(\varphi\in C_c^\infty(\mathbb R)\) with \(\int_{\mathbb R}\varphi(h)\,dh=1\). Convergence in \(\mathrev{\mathcal W_2}\), together with \(\mathbb E[w\mathcal L_{\mathrm{ar}}^{\Re}]=0\), therefore gives
\[
  \frac1T\int_T^{2T}\int_{\mathbb R}
       \varphi(h)\log|\zeta(s_{t+h})|\,dh\,dt=o(1).
\]
Put \(g(u):=\log|\zeta(s_u)|\). For every fixed \(A>0\), the classical local factorization of \(\zeta\), together with the bound \(N(u+A+1)-N(u-A-1)\ll_A\log u\), yields \(\int_{u-A}^{u+A}|g(v)|\,dv\ll_A\log u\); see \cite[Theorem~9.6(B)]{TitchmarshZeta1986}. Using the decay of $\varphi$, \textcolor{black}{we partition} the $h$-integrals into the regions $\mathrev{[m,m+1)}$, $\mathrev{m}\in\mathbb{Z}$, and \textcolor{black}{sum up to obtain}
\[
  \frac1T\int_T^{2T}\int_{\mathbb R}
       \varphi(h)g(t+h)\,dh\,dt
  =
  \frac1T\int_T^{2T}g(t)\,dt
  +O_\varphi\!\left(\frac{\log T}{T}\right).
\]
Littlewood's lemma, in the form \cite[Theorem~9.15]{TitchmarshZeta1986}, gives
\[
  \int_T^{2T}g(t)\,dt
  =
  2\pi  \sum_{\substack{
                  T<\gamma\le 2T\\\sigma>\frac{1}{2}}}
       \left(\sigma-\frac12\right)
  +O(\log T),
\]
\textcolor{black}{with zeros counted with multiplicity}, and hence proves \eqref{eq:zero-density-estimate}.

\noindent\emph{The converse implication.}
Assume \eqref{eq:zero-density-estimate}. Let $0<\Delta_T\leq1$ \textcolor{black}{satisfy} $\Delta_T\log T\to\infty$, \textcolor{black}{and suppose that} either $\Delta_T=1$ or
$\Delta_T\to0$\textcolor{black}{. Use} $\mathcal L_{T,\Delta_T\mathrev{,\eta_T}}$ from Proposition~\ref{mollifyingzeta}. \mathrev{For each $s>0$, take $\eta_T$ as in Section~\ref{sec:smoothing-Im-log-zeta}.} We shall prove that, for every $s>0$,
\begin{equation}
 \E_{\mu_T}
 \left\|w(\cdot)\left[
 \log\left|\zeta\left(s_{t+\Delta_T(\cdot)}\right)\right|
 -
 \Re\mathcal L_{T,\Delta_T\mathrev{,\eta_T}}(t,\cdot)
 \right]\right\|_{H^{-s}(\R)}^2
 \longrightarrow0.
 \label{eq:conditional-real-prime-approximation}
\end{equation}
The idea of the proof is similar to \textcolor{black}{that in} Section \ref{sec:smoothing-Im-log-zeta}, and we will obtain \textcolor{black}{analogous versions} of \eqref{eq:log-raw-smoothed-weighted} and \eqref{eq:unconditional-imaginary-mollification} for $\log|\zeta|$. The \textcolor{black}{proofs of} both equations \textcolor{black}{handle} the case where $|\Delta_T h|>T/2$ using a bound on $S(t)$; however, handling this region for $\log|\zeta|$ is different. By the local factorization \cite[Theorem~9.6(B), p.~218]{TitchmarshZeta1986}, the local zero-counting bound, and Cauchy-Schwarz, we have
\[
 \int_v^{v+1}|\log|\zeta(s_u)||^2\,\dd u
 \ll\log^2(2+|v|),\qquad v\in\R.
\] Partitioning $[T+z,2T+z]$ into unit intervals and summing up\textcolor{black}{,} we have \begin{equation}\label{eq:second-moment-of-log-zeta}
     \E_{\mu_T}\bigl|\log|\zeta(s_{t+z})|\bigr|^2
 \ll\log^2(2+T+|z|)
\end{equation} uniformly over $z\in\mathbb{R}$. Since $G\geq0$ and $\int G=1$, Jensen's inequality gives the corresponding bound for $\log|\zeta|*G^{\eta_T}$. Also, $\sup_{t,h}|\mathcal L_{T,\Delta_T,\eta_T}(t,h)|^2
\ll e^{1/\eta_T}=T^{o(1)}$. Consequently, by partitioning the region $|h|>\frac{T}{2\Delta_T}$ into the \textcolor{black}{regions} $\frac{2^jT}{2\Delta_T}<|h|<\frac{2^{j+1}T}{2\Delta_T}$ and summing up using \eqref{eq:second-moment-of-log-zeta}, we have
\begin{align*}
 &\E_{\mu_T}\int_{|\Delta_T h|>\frac{T}{2}}w(h)^2
 \left(
 |\log|\zeta|(s_{t+\Delta_T h})|^2
 +|(\log|\zeta|*G^{\eta_T})(s_{t+\Delta_T h})|^2
 +|\mathcal L_{T,\Delta_T,\eta_T}(t,h)|^2
 \right)\,\dd h\\
 \ll&
 \left(\frac{\Delta_T}{T}\right)^3
 \left(\log^2T+e^{1/\eta_T}\right)=o(1).
\end{align*}
We may hence restrict our \textcolor{black}{attention to the region} $|h|\le\frac{T}{2\Delta_T}$ \textcolor{black}{when proving analogous versions of} \eqref{eq:log-raw-smoothed-weighted} and \eqref{eq:unconditional-imaginary-mollification} for $\log|\zeta|$. A similar version of \eqref{eq:log-raw-smoothed-weighted} for $\log|\zeta|$ \textcolor{black}{follows} from the same idea \textcolor{black}{used in} its proof and the following Selberg--Tsang approximation \cite[Theorem~5.1]{Tsang1984Distribution}:
\[
 \frac1T\int_{T/2}^{5T/2}
 \left|
 \log|\zeta(s_u)|
 -
 \Re\sum_{p\leq T^{1/200}}\frac{p^{-iu}}{\sqrt p}
 \right|^2\,\dd u
 \ll1
\]
\textcolor{black}{to handle} the part where $|h|\le\frac{T}{2\Delta_T}$. Indeed, 
\begin{align}
 \E_{\mu_T}
 \left\|w(\cdot)\left[
 \log|\zeta(s_{t+\Delta_T(\cdot)})|
 -
 \left(\log|\zeta|*{\mathrev{G}}^{\mathrev{\eta_T}}\right)
       (s_{t+\Delta_T(\cdot)})
 \right]\right\|_{H^{-s}(\R)}^2
 =o_s(1).
 \label{eq:real-removal-of-smoothing}
\end{align}
Next, we need to obtain a similar version of Proposition \ref{mollifyingzeta}. Here is where the horizontal displacement of the zeros of $\zeta$ arose. Selberg's convolution formula \cite[Lemma~3]{Dobner2024} gives, uniformly for $T/2\leq u\leq5T/2$,
\begin{align}
 \left(\log|\zeta|*{\mathrev{G}}^{\mathrev{\eta_T}}\right)(s_u)-
 \Re\sum_{\mathrev{j\log p\leq\eta_T^{-1}}}
 \frac{p^{-iju} \widehat {\mathrev{G}}\left(-\mathrev{\eta_T}j\log p\right)}{jp^{j/2}}=
2\pi\sum_{\substack{\rho=\sigma+i\gamma\\\sigma>\frac{1}{2}}}
 \int_0^{\sigma-\frac{1}{2}}
 \Re {\mathrev{G}}^{\mathrev{\eta_T}}(u-\gamma+iv)\,\dd v
 +o(1).
 \label{eq:real-selberg-convolution}
\end{align}
We compare the sum over zeros with
\[
2\pi\sum_{\substack{\rho=\sigma+i\gamma\\\sigma>\frac{1}{2}}}
 \int_0^{\sigma-\frac{1}{2}}
 \Re {\mathrev{G}}^{\mathrev{\eta_T}}(u-\gamma)\,\dd v =2\pi\sum_{\substack{\rho=\sigma+i\gamma\\\sigma>\frac{1}{2}}}
 \left(\sigma-\frac12\right)
 {\mathrev{G}}^{\mathrev{\eta_T}}(u-\gamma).
\]
Since ${\mathrev{G}}\geq0$ and $\int {\mathrev{G}}=1$, under \eqref{eq:zero-density-estimate}, its first moment satisfies
\begin{align}
 &\frac1T\int_{T/2}^{5T/2}
 \sum_{\substack{\rho=\sigma+i\gamma\\\sigma>\frac{1}{2}}}
 \left(\sigma-\frac12\right)
 {\mathrev{G}}^{\mathrev{\eta_T}}(u-\gamma)\,\dd u\ll
 \frac1T
 \sum_{\substack{T/4<\gamma\leq4T\\\sigma>\frac{1}{2}}}
 \left(\sigma-\frac12\right)
 +o(1)
 =o(1).
 \label{eq:real-zero-first-moment}
\end{align}
The remaining zeros with $\gamma$ outside $[T/4,4T]$ contribute $o(1)$ by the Schwartz decay of ${\mathrev{G}}$ and the classical zero-counting bound. The localized zero moment estimate of Maples and Rodgers \cite[Lemma~4.3]{MaplesRodgers2015}, with $H=\frac{\eta_T\log T}{2\pi}$ and weight $f(a)=a/(\eta_T\log T)$, gives
\begin{equation}
 \frac1T\int_{T/2}^{5T/2}
 \left|
 \sum_{\substack{\rho=\sigma+i\gamma\\\sigma>\frac{1}{2}}}
 \left(\sigma-\frac12\right)
 {\mathrev{G}}^{\mathrev{\eta_T}}(u-\gamma)
 \right|^4\,\dd u
 \ll1.
 \label{eq:real-zero-fourth-moment}
\end{equation}
Interpolating \eqref{eq:real-zero-first-moment} and \eqref{eq:real-zero-fourth-moment} by H\"older's inequality \textcolor{black}{yields}
\begin{equation}
 \frac1T\int_{T/2}^{5T/2}
 \left|
 \sum_{\substack{\rho=\sigma+i\gamma\\\sigma>1/2}}
 \left(\sigma-\frac12\right)
 {\mathrev{G}}^{\mathrev{\eta_T}}(u-\gamma)
 \right|^2\,\dd u
 =o(1).
 \label{eq:real-zero-boundary-second-moment}
\end{equation}
It remains to control the displacement error caused by $\Re {\mathrev{G}}^{\mathrev{\eta_T}}(u-\gamma+iv)- {\mathrev{G}}^{\mathrev{\eta_T}}(u-\gamma)$. Since $\widehat {\mathrev{G}}\in C_c^\infty([-1,1])$, Fourier inversion gives, for $y\geq0$,
\[
 |{\mathrev{G}}(x+iy)-{\mathrev{G}}(x)|
 \ll
 \frac{y(1+y)^2e^y}{1+x^2}.
\]
Apply \cite[Lemma~4.3]{MaplesRodgers2015} again, now with the second moment and the weight
\[
 f(a)=
 \mathrev{\frac{a^2}{(\eta_T\log T)^2}}
 \left(1+\mathrev{\frac a{\eta_T\log T}}\right)^2
 e^{\mathrev{\frac{a}{\eta_T\log T}}},
\]
which gives
\begin{align}
 &\frac1T\int_{T/2}^{5T/2}
 \left|
 \sum_{\substack{\rho=\sigma+i\gamma\\\sigma>1/2}}
 \int_0^{\sigma-1/2}
 \left[
 \Re {\mathrev{G}}^{\mathrev{\eta_T}}(u-\gamma+iv)
 -
 {\mathrev{G}}^{\mathrev{\eta_T}}(u-\gamma)
 \right]\dd v
 \right|^2\,\dd u\ll\mathrev{(\eta_T\log T)^{-2}}=o(1).
 \label{eq:real-zero-complex-displacement}
\end{align}
Together, \eqref{eq:real-zero-boundary-second-moment} and \eqref{eq:real-zero-complex-displacement} \textcolor{black}{show} that the zero contribution in \eqref{eq:real-selberg-convolution} tends to zero in $L^2([T/2,5T/2],\dd u/T)$. Substituting $u=t+\Delta_T h$ consequently gives the required weighted $L^2$ approximation on $|\Delta_T h|\leq T/2$. On the complementary region, rapid decay of ${\mathrev{G}}$, the second moment bound for $|\log|\zeta||^2$ on unit intervals and the decay of $w$ \textcolor{black}{show} that their contribution is $o(1)$. Finally, Sobolev embedding of $\mathrev{L^2(\mathbb R)}$ into $\mathrev{H^{-s}(\mathbb R)}$ gives
\begin{align*}
&\E_{\mu_T}\left\|w(\cdot)\left[
 \left(\log|\zeta|*{\mathrev{G}}^{\mathrev{\eta_T}}\right)
 (s_{t+\Delta_T(\cdot)})-
 \Re\sum_{\mathrev{j\log p\leq\eta_T^{-1}}}
 \frac{p^{-ij(t+\Delta_T(\cdot))}
 \widehat {\mathrev{G}}\left(-\mathrev{\eta_T}j\log p\right)}
 {jp^{j/2}}
 \right]\right\|_{H^{-s}(\R)}^2=o_s(1).
\end{align*}
for any $s>0$. Combining the preceding estimate with \eqref{eq:real-removal-of-smoothing} proves \eqref{eq:conditional-real-prime-approximation}.

The remaining probabilistic argument for the proof of Conjecture~\ref{conj:Re-log-zeta-field} follows by the
same argument as for the imaginary part, taking real
parts in the limits of complex Dirichlet \textcolor{black}{polynomials} proved
in Section~\ref{sec:short-dirichlet-computation}.

\bibliographystyle{alpha}
\bibliography{reference}

\end{document}